\documentclass[11pt,a4paper]{article}
\usepackage[T1]{fontenc}
\usepackage[utf8]{inputenc}
\usepackage{amsmath,amssymb,amsthm,mathtools}
\usepackage{lineno,authblk,float,booktabs,enumitem}
\usepackage{graphicx}
\usepackage{geometry}
\usepackage{hyperref}
\hypersetup{colorlinks=true,linkcolor=blue,citecolor=blue,urlcolor=blue}

\newtheorem{theorem}{Theorem}[section]
\newtheorem{proposition}[theorem]{Proposition}
\newtheorem{lemma}[theorem]{Lemma}
\newtheorem{corollary}[theorem]{Corollary}
\theoremstyle{definition}

\theoremstyle{remark}
\newtheorem{remark}[theorem]{Remark}

\numberwithin{equation}{section}
\allowdisplaybreaks[2]
\setlist[enumerate]{itemsep=2pt,topsep=4pt}

\renewcommand{\d}{\mathrm{d}}
\newcommand{\N}{\mathbb N}
\newcommand{\R}{\mathbb R}
\newcommand{\C}{\mathbb C}
\newcommand{\Z}{\mathbb Z}
\newcommand{\E}{\mathbb E}
\newcommand{\B}{\mathcal B}
\newcommand{\Var}{\operatorname{Var}}
\newcommand{\Cov}{\operatorname{Cov}}
\newcommand{\Lip}{\operatorname{Lip}}
\newcommand{\one}{\mathbf 1}
\newcommand{\Li}{\operatorname{Li}_2}

\title{Mixing Properties and Limit Theorems for Digit Sums of $r$-Generalized Continued Fractions}

\author[1]{Alexandru Ionel Toma}
\affil[1]{Faculty of Applied Sciences, National University of Science and Technology POLITEHNICA Bucharest, Splaiul Independentei 313, 060042 Bucharest, Romania\\
e-mail: \href{mailto:toma.alexandru87@yahoo.com}{toma.alexandru87@yahoo.com}}

\author[1,2]{Gabriela Ileana Sebe\thanks{Corresponding author}}
\affil[2]{Gheorghe Mihoc-Caius Iacob Institute of Mathematical Statistics and Applied Mathematics of the Romanian Academy, Calea 13 Sept. 13, 050711 Bucharest, Romania\\ e-mail: \href{mailto:igsebe@yahoo.com}{igsebe@yahoo.com}}

\date{}

\begin{document}
\maketitle

\begin{abstract}
The $r$-generalized continued fraction expansion, $r>0$, is a
one-parameter family of continued fractions whose digits are
nonnegative integers, the digit $0$ included. We prove that, for
every $r>0$, the digit sequence is exponentially $\psi$-mixing with
respect to the invariant measure of the associated Gauss-type map.
The proof combines a distortion estimate for the Perron--Frobenius
operator acting on cylinder indicators with a Gauss--Kuzmin
estimate in the Lipschitz norm, which we prove for all $r>0$ by a
quasi-compactness argument. For $0<r\le1$ the method gives an explicit bound for the mixing
coefficients in terms of the Hurwitz zeta function. We then use this property to extend three classical results on sums of partial
quotients: Khinchin's weak law of large numbers, with normalization
$n\log n$ and limit $1/\log(1+r)$; the Diamond--Vaaler strong law
for the sum with its largest digit removed; and Philipp's theorem,
which rules out a strong law for every regular norming sequence.
For bounded functions of the digits we prove a central limit
theorem and a large deviation principle, and we show that the
asymptotic variance vanishes only for constant functions. Finally,
we describe the behaviour of the Khinchin-type and L\'evy-type
constants and of the entropy as $r\to0$ and as $r\to\infty$.
\end{abstract}



\section{Introduction}
\label{sec:intro}

For the regular continued fraction (RCF) expansion, the first
partial quotient has infinite mean under the Gauss measure, so the
usual laws of large numbers say nothing about the sum of the first
$n$ partial quotients. Khinchin \cite{Khinchin1935} showed that this
sum, divided by $n\log n$, still converges in probability to
$1/\log 2$. The convergence cannot be improved to almost sure
convergence. By a general theorem of Aaronson \cite{Aaronson1977},
the ergodic sums of a non-negative, non-integrable function under an
ergodic probability-preserving transformation admit no normalizing
sequence for which they converge almost surely to a finite positive
limit. For the RCF digits, Philipp \cite{Philipp1988} proved the finer
dichotomy recalled in Theorem~\ref{thm:intro-philipp} below. On the
other hand, Diamond and Vaaler \cite{DiamondVaaler1986} found that a
strong law does hold once the largest partial quotient is taken out of
the sum. Nakada and Natsui \cite{NakadaNatsui2002} extended this result
to Nakada's $\alpha$-continued fractions with $1/2\le\alpha<1$, and
Aaronson and Nakada \cite{AaronsonNakada2003} studied the effect of
such trimming on the strong law for general non-negative,
non-integrable, mixing stationary processes. Results of the same kind
have recently been obtained for $\theta$-expansions
\cite{RusuSebeLascu} and for R\'enyi-type continued fractions
\cite{LascuMihalcea}. Bonanno and Schindler \cite{BonannoSchindler2025}
determined the almost sure behaviour of the digit sums of the backward
(R\'enyi-type) and even-integer continued fractions.

Here we carry out the same programme for the $r$-generalized
continued fraction ($r$-GCF) expansion introduced in \cite{Sanchez}.
For $r>0$ the expansion is generated by the map
\begin{equation}
\label{eq:Tr}
T_r(x)=
\begin{cases}
0, & x=0,\\[2mm]
\displaystyle
\frac{1-x}{rx}
-\left\lfloor\frac{1-x}{rx}\right\rfloor,
& x\in(0,1].
\end{cases}
\end{equation}
Here and throughout the paper, for a real number $u$ we write
$\lfloor u\rfloor$ for the integer part of $u$, that is, the largest
integer not exceeding $u$, and $\lceil u\rceil$ for the smallest
integer not less than $u$. Thus $T_r$ is defined on $[0,1]$, with
$T_r(0)=0$ understood as an extension at the endpoint.

To distinguish points with finite and infinite expansions, put
\[
E_r:=\bigcup_{n=0}^{\infty}T_r^{-n}(\{0\}),
\qquad
\Omega_r:=[0,1]\setminus E_r.
\]
The set $E_r$ is countable: each point has at most countably many
preimages under $T_r$, and the same is therefore true of every
iterated preimage of $\{0\}$. In particular, $\Omega_r$ has full
Lebesgue measure, and hence also full measure for the invariant
measure $G_r$ introduced in \eqref{eq:Gr} below.

Every $x\in\Omega_r$ has an infinite $r$-generalized continued
fraction expansion
\begin{equation}
\label{eq:rGCF}
x=\cfrac{1}{1+a_1r+\cfrac{r}{1+a_2r+\cfrac{r}{1+a_3r+\ddots}}}
=:[a_1,a_2,a_3,\ldots]_r,
\end{equation}
where
\[
a_1(x)=\left\lfloor\frac{1-x}{rx}\right\rfloor\in\N_0:=\{0, 1, 2, \ldots \},
\quad
a_{n+1}(x)=a_1\bigl(T_r^n(x)\bigr),\quad n \in\N:=\{1, 2, \ldots \}.
\]
When $r=1$ we recover the regular continued fraction expansion,
with every digit lowered by one. The map $T_r$ preserves the
probability measure
\begin{equation}
\label{eq:Gr}
\d G_r(x)=\frac{r}{\log(1+r)}\,\frac{\d x}{1+rx},
\quad x\in[0,1],
\end{equation}
found in \cite{Sanchez}. The metrical theory of the expansion is
developed in \cite{TomaSebe1}. There the digit process is described
as a random system with complete connections (RSCC)
\cite{IosifescuGrigorescu}, and a
Gauss--Kuzmin theorem with exponential rate is proved for all
$r>0$. For $0<r\le1$, explicit rates were later obtained in
\cite{TomaSebe2} with the methods of Sz\"usz and Wirsing.

The $r$-GCF case differs from the ones treated in
\cite{RusuSebeLascu,LascuMihalcea} in a few respects. The digit $0$
is admissible, and its frequency
\[
G_r(a_1=0)=\frac{1}{\log(1+r)}\log\frac{(1+r)^2}{1+2r}
\]
tends to $1$ as $r\to\infty$. The parameter varies over a
continuum, and every constant in the limit theorems depends on it.
Finally, the $\psi$-mixing property, which drives all the proofs,
was not available. In \cite{RusuSebeLascu} it was taken from the
theory of Gibbs--Markov maps and in \cite{LascuMihalcea} from earlier
work. Here we derive it from the Lipschitz-norm Gauss--Kuzmin
estimate established in Section~\ref{sec:prelim}, together
with the distortion bound of Lemma~\ref{lem:distortion}.
For $0<r\le1$, the explicit Sz\"usz and Wirsing estimates
of \cite{TomaSebe2} yield sharper mixing rates.

\medskip
\noindent\textbf{Notation.} Throughout the paper,
\[
S_{r,n}:=\sum_{k=1}^n a_k,
\qquad
L_{r,n}:=\max_{1\le k\le n}a_k,
\qquad n\ge1.
\]

\subsection{Main results}

\begin{theorem}[$\psi$-mixing]
\label{thm:intro-mixing}
For every $r>0$ there are constants $D_r>0$ and $\rho_r\in(0,1)$
with the following property. If $k,n\ge1$,
$A\in\sigma(a_1,\ldots,a_k)$ and
$B\in\sigma(a_{k+n},a_{k+n+1},\ldots)$, then
\[
\bigl|G_r(A\cap B)-G_r(A)G_r(B)\bigr|
\le D_r\rho_r^{\,n}\,G_r(A)G_r(B).
\]
If $0<r\le1$, the inequality holds with $D_r\rho_r^{\,n}$ replaced
by $r(1+r)\,\eta_r^{\,n-1}$, for all $n\ge1$, where
\[
\eta_r=\frac{2}{r^2}\,\zeta\Bigl(3,\frac1r\Bigr)
-\frac1r\,\zeta\Bigl(2,\frac1r\Bigr)\in(0,r)
\]
is the Sz\"usz coefficient of \cite{TomaSebe2}.
\end{theorem}

\begin{theorem}[Khinchin's weak law]
\label{thm:intro-khinchin}
For every $r>0$ and every $\varepsilon>0$,
\[
\lim_{n\to\infty}
G_r\left(\left|\frac{S_{r,n}}{n\log n}-\frac{1}{\log(1+r)}\right|
>\varepsilon\right)=0.
\]
\end{theorem}

\begin{theorem}[Diamond--Vaaler law]
\label{thm:intro-DV}
For every $r>0$ and $G_r$-almost every $x\in[0,1]$,
\[
\lim_{n\to\infty}\frac{S_{r,n}(x)-L_{r,n}(x)}{n\log n}
=\frac{1}{\log(1+r)}.
\]
\end{theorem}

\begin{theorem}[Philipp's dichotomy]
\label{thm:intro-philipp}
Let $r>0$, and let $(a(n))_{n\ge1}$ be a sequence of positive
numbers such that $a(n)/n$ is non-decreasing. For $G_r$-almost
every $x\in[0,1]$,
\[
\lim_{n\to\infty}\frac{S_{r,n}(x)}{a(n)}=0
\qquad\text{if}\qquad \sum_{n\ge1}\frac{1}{a(n)}<\infty,
\]
and
\[
\limsup_{n\to\infty}\frac{S_{r,n}(x)}{a(n)}=\infty
\qquad\text{if}\qquad \sum_{n\ge1}\frac{1}{a(n)}=\infty.
\]
\end{theorem}

The measure $G_r$ and the Lebesgue measure $\lambda$ are
equivalent. More precisely,
\begin{align}
\label{eq:dens-bounds}
\frac{\log(1+r)}{r}
\;&\le\;
\frac{\d\lambda}{\d G_r}(x)=\frac{\log(1+r)}{r}\,(1+rx) \nonumber 
\\ 
&\le
\frac{(1+r)\log(1+r)}{r},
\qquad x\in[0,1].
\end{align}
Hence Theorems~\ref{thm:intro-DV} and~\ref{thm:intro-philipp} hold
$\lambda$-almost everywhere as well, and in
Theorem~\ref{thm:intro-khinchin} the measure $G_r$ may be replaced
by $\lambda$.

Beyond digit sums, we look at sums $\sum_{k\le n}g(a_k)$ with
$g:\N_0\to\R$ bounded. For these we prove a central limit theorem
(Theorem~\ref{thm:CLT}) and a large deviation principle
(Theorem~\ref{thm:LDP}), and we describe the pressure function near
the origin (Proposition~\ref{prop:pressure}). The asymptotic
variance is zero only when $g$ is constant. The proof of this fact
uses the full-branch structure of $T_r$ and a continuous solution
of a cohomological equation.

Section~\ref{sec:constants} is devoted to three ergodic constants:
the Khinchin-type constant of the partial denominators $1+ra_n$, the
L\'evy-type constant
\[
\lim_{n\to\infty}\frac1n\log q_{r,n}(x)
=-\frac{\Li(-r)}{\log(1+r)}
\qquad\text{for almost every }x,
\]
and the metric entropy of $T_r$. These three quantities were
determined in \cite[Chapters~5 and~6]{Sanchez} and we recall them in
Theorem~\ref{thm:constants}. What we add is a form of the
Khinchin-type constant that is better suited to numerical
computation, the limits $K_r\to e$ as $r\to0$ and $K_r\to2$ as
$r\to\infty$, the asymptotic behaviour of the L\'evy-type constant
and of the entropy at both ends of the parameter range, and the
lower bound $h_r\ge\log(1+1/r)$ for the entropy
(Proposition~\ref{prop:asymptotics}).

\medskip
\noindent\textbf{Organization.} Section~\ref{sec:prelim} collects
what we need from \cite{TomaSebe1,TomaSebe2}, proves a
Gauss--Kuzmin estimate in the Lipschitz norm, and computes the
distribution of one digit. The $\psi$-mixing property is proved in
Section~\ref{sec:mixing}. Sections~\ref{sec:khinchin},
\ref{sec:DV} and~\ref{sec:philipp} contain the proofs of
Theorems~\ref{thm:intro-khinchin}, \ref{thm:intro-DV}
and~\ref{thm:intro-philipp}. Bounded observables are treated in
Section~\ref{sec:bounded}, the ergodic constants in
Section~\ref{sec:constants}, and some open questions are listed in
Section~\ref{sec:conclusion}.

\section{Preliminaries}
\label{sec:prelim}

\subsection{Convergents, cylinders and inverse branches}

We use the notation of \cite{TomaSebe1}. Throughout, we work on
the set
\[
\Omega_r=[0,1]\setminus
\bigcup_{n=0}^{\infty}T_r^{-n}(\{0\}),
\]
whose elements have infinite $r$-GCF expansions. The convergents
$p_{r,n}/q_{r,n}:=[a_1,\ldots,a_n]_r$ are given by
\[
p_{r,0}=0,\quad q_{r,0}=1,\quad p_{r,1}=1,\quad q_{r,1}=1+a_1r,
\]
and, for $n\ge2$,
\[
p_{r,n}=(1+a_nr)\,p_{r,n-1}+r\,p_{r,n-2},
\qquad
q_{r,n}=(1+a_nr)\,q_{r,n-1}+r\,q_{r,n-2}.
\]
For $n\ge1$ and $x\in\Omega_r$ they satisfy
\begin{align}
&p_{r,n}q_{r,n-1}-p_{r,n-1}q_{r,n}=(-r)^{n-1},
\label{eq:det}\\
&x=\frac{p_{r,n}+rT_r^n(x)\,p_{r,n-1}}{q_{r,n}+rT_r^n(x)\,q_{r,n-1}},
\label{eq:x-id}
\end{align}
and $q_{r,n-1}\le q_{r,n}$.

The inverse branches of $T_r$ are
\begin{equation}
\label{eq:branches}
u_{r,i}(y)=\frac{1}{1+ir+ry},
\quad y\in[0,1],\quad i\in\N_0.
\end{equation}
The branch $u_{r,i}$ maps $[0,1)$ onto
\[
I_r(i)=\left(\frac{1}{1+(i+1)r},\,\frac{1}{1+ir}\right],
\]
which is the set of points whose first digit equals $i$. More
generally, for $(i_1,\ldots,i_k)\in\N_0^k$ we write
\[
I_r(i_1,\ldots,i_k)=\{x\in\Omega_r:\ a_1(x)=i_1,\ldots,a_k(x)=i_k\}
\]
for the cylinder of order $k$, and
$\chi_{i_1\cdots i_k}=u_{r,i_1}\circ\cdots\circ u_{r,i_k}$. If the
numbers $p_{r,j},q_{r,j}$ are computed from $i_1,\ldots,i_k$, then
\eqref{eq:x-id} and \eqref{eq:det} give
\begin{equation}
\label{eq:psi}
\chi_{i_1\cdots i_k}(t)
=\frac{p_{r,k}+rt\,p_{r,k-1}}{q_{r,k}+rt\,q_{r,k-1}},
\qquad
\bigl|\chi_{i_1\cdots i_k}'(t)\bigr|
=\frac{r^k}{(q_{r,k}+rt\,q_{r,k-1})^2}.
\end{equation}
In particular \cite{TomaSebe1},
\begin{equation}
\label{eq:cyl-length}
\lambda\bigl(I_r(i_1,\ldots,i_k)\bigr)
=\frac{r^k}{q_{r,k}\,(q_{r,k}+r\,q_{r,k-1})}
\le(1+r)\left(\frac{r}{1+r}\right)^{k}.
\end{equation}
The cylinders therefore generate the Borel $\sigma$-algebra of
$[0,1]$, up to $\lambda$-null sets.

\subsection{The Perron--Frobenius operator and the Gauss--Kuzmin theorems}

For $i\in\N_0$ and $x\in[0,1]$, let
\[
P_{r,i}(x)=
\frac{r(1+rx)}
{(1+ir+rx)(1+(i+1)r+rx)}.
\]
These numbers are positive and add up to $1$, since
\[
P_{r,i}(x)
=(1+rx)\left(
\frac{1}{1+ir+rx}
-\frac{1}{1+(i+1)r+rx}
\right).
\]
The Perron--Frobenius operator of $T_r$ with respect to $G_r$
is given by
\begin{equation}
\label{eq:Ur}
U_rf(x)=\sum_{i=0}^\infty
P_{r,i}(x)f\bigl(u_{r,i}(x)\bigr).
\end{equation}

For $1\le p<\infty$, we denote by $L^p(G_r)$ the space of
(classes of) Borel functions $f$ on $[0,1]$ such that
$\int_0^1|f|^p\,\d G_r<\infty$, and by $L^\infty(G_r)$ the
space of $G_r$-essentially bounded Borel functions on $[0,1]$.
Since $G_r$ and the Lebesgue measure $\lambda$ are equivalent
(see \eqref{eq:dens-bounds}), these spaces coincide, as sets,
with $L^p(\lambda)$ and $L^\infty(\lambda)$, respectively; for
finite $p$, the corresponding norms are equivalent.

The operator $U_r$ is characterized by the duality relation
\begin{equation}
\label{eq:duality}
\int_0^1(U_r^mf)v\,\d G_r
=
\int_0^1 f(v\circ T_r^m)\,\d G_r,
\qquad
f\in L^1(G_r),\quad v\in L^\infty(G_r),\quad m\ge0.
\end{equation}
We have $U_r\one=\one$, the operator $U_r$ maps $C([0,1])$
into itself, and
\begin{equation}
\label{eq:pull-out}
U_r\bigl(f\cdot(v\circ T_r)\bigr)=v\cdot U_rf.
\end{equation}

Let $L([0,1])$ be the Banach space of Lipschitz functions on
$[0,1]$, endowed with the norm
\[
\|f\|_L:=\|f\|_\infty+\Lip(f),
\]
where
\[
\|f\|_\infty=\sup_{x\in[0,1]}|f(x)|,
\qquad
\Lip(f)=
\sup_{\substack{x,y\in[0,1]\\x\ne y}}
\frac{|f(x)-f(y)|}{|x-y|}.
\]
We write
\[
G_r(f):=\int_0^1f\,\d G_r.
\]

\begin{theorem}
\label{thm:GK1}
Let $r>0$. There are constants $C_r>0$ and
$\rho_r\in(0,1)$ such that
\begin{equation}
\label{eq:GK1}
\|U_r^nf-G_r(f)\one\|_L
\le C_r\rho_r^{\,n}\|f\|_L,
\qquad
f\in L([0,1]),\quad n\ge1.
\end{equation}
\end{theorem}

\begin{proof}
Put
\[
\omega_r:=\frac{1+\sqrt{1+4r}}2,
\qquad
\beta_r:=\frac{r}{\omega_r^2}.
\]
Then
\[
\omega_r^2=\omega_r+r,
\qquad
0<\beta_r=1-\frac1{\omega_r}<1.
\]

Let $w=(i_1,\ldots,i_n)$ be a word of length $n$, and let
$\chi_w$ be the corresponding inverse branch. We use the
notation $q_{r,j}=q_{r,j}(w)$ for the denominators associated
with this word. The recurrence for the denominators gives
\[
q_{r,j}\ge q_{r,j-1}+r q_{r,j-2},
\qquad j\ge2.
\]
Since $q_{r,0}=1\ge\omega_r^{-1}$ and $q_{r,1}\ge1$, induction
yields
\[
q_{r,j}\ge\omega_r^{j-1},
\qquad j\ge1,
\]
because $\omega_r^{j-2}+r\,\omega_r^{j-3}=\omega_r^{j-3}(\omega_r+r)
=\omega_r^{j-1}$.
By the determinant identity and the formula for the inverse
branches in \eqref{eq:psi}, we obtain
\begin{equation}
\label{eq:GK-branch}
|\chi_w'(x)|
=\frac{r^n}{(q_{r,n}+rxq_{r,n-1})^2}
\le\omega_r^2\beta_r^n.
\end{equation}
In particular,
\[
\omega_r^2\beta_r^n
=r\beta_r^{n-1}\le r,
\qquad n\ge1.
\]

Let
\[
\gamma_r(x)=\frac{r}{\log(1+r)}\frac1{1+rx}
\]
be the density of $G_r$, and define
\[
P_w(x)=
\frac{\gamma_r(\chi_w(x))|\chi_w'(x)|}{\gamma_r(x)}.
\]
The chain rule and the definition of $U_r$ imply that
\[
U_r^nf(x)=
\sum_{w\in\N_0^n}P_w(x)f(\chi_w(x)),
\qquad
P_w(x)>0,\quad
\sum_{w\in\N_0^n}P_w(x)=1.
\]
Here the words are indexed in the order corresponding to the
composition of inverse branches; this is a reindexing of the
words arising directly from the iteration of $U_r$.

Using the convergent formula \eqref{eq:psi}, we have
\[
P_w(x)=
\frac{(1+rx)r^n}
{(1+r\chi_w(x))(q_{r,n}+rxq_{r,n-1})^2}.
\]
Consequently,
\[
\frac{P_w'(x)}{P_w(x)}
=
\frac{r}{1+rx}
-\frac{r\chi_w'(x)}{1+r\chi_w(x)}
-\frac{2rq_{r,n-1}}{q_{r,n}+rxq_{r,n-1}}.
\]
Since $q_{r,n-1}\le q_{r,n}$, estimate
\eqref{eq:GK-branch} gives
\[
\left|\frac{P_w'(x)}{P_w(x)}\right|
\le r+r^2+2r=r^2+3r=:\kappa_r.
\]
It follows that
\[
\sum_{w\in\N_0^n}|P_w'(x)|
\le \kappa_r\sum_{w\in\N_0^n}P_w(x)
=\kappa_r.
\]
Integrating this inequality over the interval with endpoints
$x$ and $y$, and applying Tonelli's theorem, we obtain
\begin{equation}
\label{eq:GK-weight}
\sum_{w\in\N_0^n}|P_w(x)-P_w(y)|
\le \kappa_r|x-y|.
\end{equation}

For $x,y\in[0,1]$, we write
\[
\begin{aligned}
U_r^nf(x)-U_r^nf(y)
={}&\sum_w(P_w(x)-P_w(y))f(\chi_w(x))\\
&+\sum_wP_w(y)
  \bigl(f(\chi_w(x))-f(\chi_w(y))\bigr).
\end{aligned}
\]
By \eqref{eq:GK-branch}, \eqref{eq:GK-weight}, and
$\sum_wP_w(y)=1$, we obtain
\begin{equation}
\label{eq:GK-DF}
\Lip(U_r^nf)
\le \kappa_r\|f\|_\infty
+\omega_r^2\beta_r^n\Lip(f).
\end{equation}
Moreover, since $U_r$ is a Markov operator,
\[
\|U_r^nf\|_\infty\le\|f\|_\infty.
\]

Combining the last two estimates, we obtain, for every $n\ge1$,
\begin{equation}
\label{eq:GK-DF-strong}
\|U_r^nf\|_L
\le \omega_r^2\beta_r^n\|f\|_L
+(1+\kappa_r)\|f\|_\infty .
\end{equation}
In particular, the powers of $U_r$ are uniformly bounded on
$L([0,1])$, so the spectral radius of $U_r$ on $L([0,1])$ is at
most $1$. Moreover, $U_r$ maps bounded subsets of $L([0,1])$ into
bounded subsets of $L([0,1])$, which are relatively compact in
$C([0,1])$ by the Arzel\`a--Ascoli theorem. By Hennion's theorem
\cite{Hennion1993} (see also \cite[Chapter~II]{HennionHerve}),
\eqref{eq:GK-DF-strong} implies that $U_r$ is quasi-compact on
$L([0,1])$, with essential spectral radius
\[
r_{\mathrm{ess}}(U_r)\le\beta_r<1.
\]
Consequently, every point of the spectrum of $U_r$ of modulus
greater than $\beta_r$ is an isolated eigenvalue of finite
multiplicity.

We next identify the peripheral spectrum. We work on the
complexification of $L([0,1])$. Suppose that
\[
U_rf=\zeta f,\qquad |\zeta|=1,
\]
for some nonzero $f\in L([0,1])$. Put
$M=\|f\|_\infty$, and choose $x_0\in[0,1]$ such that
$|f(x_0)|=M$. Since all the weights $P_{r,i}(x_0)$ are
strictly positive and sum to $1$, equality in the triangle
inequality gives
\[
f(u_{r,i}(x_0))=\zeta f(x_0),
\qquad i\in\N_0.
\]
Iterating this argument, we obtain
\[
f(\chi_w(x_0))=\zeta^n f(x_0)
\]
for every word $w$ of length $n$.

Let $x,y\in\Omega_r$. For every $n\ge1$, there exist words
$w,v\in\N_0^n$ such that
\[
x\in\chi_w([0,1]),
\qquad
y\in\chi_v([0,1]).
\]
Since $f(\chi_w(x_0))=f(\chi_v(x_0))=\zeta^nf(x_0)$, and the
intervals $\chi_w([0,1])$, $\chi_v([0,1])$ have length at most
$\omega_r^2\beta_r^n$ by \eqref{eq:GK-branch}, we get
\[
\begin{aligned}
|f(x)-f(y)|
&\le |f(x)-f(\chi_w(x_0))|
   +|f(y)-f(\chi_v(x_0))|\\
&\le 2\Lip(f)\omega_r^2\beta_r^n.
\end{aligned}
\]
Letting $n\to\infty$, we conclude that $f(x)=f(y)$.
Since $\Omega_r$ is dense in $[0,1]$ and $f$ is continuous,
$f$ is constant on $[0,1]$. Thus $\zeta=1$, and the
eigenspace associated with $1$ consists precisely of the
constant functions.

Since the powers of $U_r$ are uniformly bounded on $L([0,1])$,
the eigenvalue $1$ has no nontrivial Jordan block; as its
eigenspace is one-dimensional, it is algebraically simple.
Since $G_r(U_rf)=G_r(f)$ and $U_r\one=\one$, the corresponding
spectral projection is
\[
\Pi_rf=G_r(f)\one.
\]

By quasi-compactness and the absence of other eigenvalues on
the unit circle, the spectral radius of the restriction of
$U_r$ to
\[
\ker G_r:=\{f\in L([0,1]):G_r(f)=0\}
\]
is strictly smaller than $1$. Thus there exist $C_r>0$ and
$\rho_r\in(0,1)$ such that
\[
\|U_r^nf\|_L\le C_r\rho_r^n\|f\|_L,
\qquad f\in\ker G_r,\quad n\ge1.
\]
Applying this estimate to $f-G_r(f)\one\in\ker G_r$, and using
$\|f-G_r(f)\one\|_L\le2\|f\|_L$, we obtain \eqref{eq:GK1} with
$C_r$ replaced by $2C_r$.
\end{proof}

Since $\|g\|_\infty\le\|g\|_L$, Theorem~\ref{thm:GK1} also
implies the corresponding Gauss--Kuzmin estimate in the
supremum norm. We next recall an explicit rate available for
$0<r\le1$.

\begin{theorem}[{\cite{TomaSebe2}}]
\label{thm:GK2}
Let $0<r\le1$ and
\[
\eta_r=\frac{2}{r^2}\,\zeta\Bigl(3,\frac1r\Bigr)
-\frac1r\,\zeta\Bigl(2,\frac1r\Bigr),
\]
where $\zeta(s,a)$ is the Hurwitz zeta function. Then
$0<\eta_r<r$, and
\begin{equation}
\label{eq:GK2}
\|U_r^nf-G_r(f)\one\|_\infty
\le\eta_r^{\,n}\|f'\|_\infty,
\qquad
f\in C^1([0,1]),\quad n\ge0.
\end{equation}
\end{theorem}

\begin{proof}[Comments on the proof]
It is shown in \cite[Section~3]{TomaSebe2} that
\[
\|(U_rf)'\|_\infty\le\eta_r\|f'\|_\infty
\]
for every $f\in C^1([0,1])$. Apply this estimate to
$h=f-G_r(f)\one$ and iterate:
\[
\|(U_r^nh)'\|_\infty
\le\eta_r^{\,n}\|f'\|_\infty.
\]
Since $G_r(U_r^nh)=G_r(h)=0$, we have, for every
$x\in[0,1]$,
\[
\begin{aligned}
|U_r^nh(x)|
&=\left|\int_0^1
  \bigl(U_r^nh(x)-U_r^nh(y)\bigr)\,\d G_r(y)\right|\\
&\le\Lip(U_r^nh)
\le\|(U_r^nh)'\|_\infty.
\end{aligned}
\]
Taking the supremum over $x\in[0,1]$ proves
\eqref{eq:GK2}.
\end{proof}

\subsection{The distribution of one digit}

Here and below, $\E$ stands for expectation with respect to $G_r$.
Since $G_r$ is $T_r$-invariant, everything we say about $a_1$ in the
next lemma holds for every $a_n$.

\begin{lemma}
\label{lem:digit}
Let $r>0$.
\begin{enumerate}[label=\upshape(\alph*)]
\item For every $i\in\N_0$,
\begin{align*}
G_r(a_1=i)&=\frac{1}{\log(1+r)}
\log\left(1+\frac{r^2}{(1+ir)(1+(i+2)r)}\right)\\
&\le\frac{1}{\log(1+r)}\cdot\frac{r^2}{(1+ir)(1+(i+2)r)} .
\end{align*}
\item For every $k\in\N_0$,
\begin{equation}
\label{eq:tail}
G_r(a_1\ge k)=\frac{1}{\log(1+r)}\log\left(1+\frac{r}{1+kr}\right).
\end{equation}
Thus $G_r(a_1\ge k)\sim 1/(k\log(1+r))$ as $k\to\infty$. Moreover,
\begin{equation}
\label{eq:tail-bounds}
\begin{aligned}
G_r(a_1>y)&\le G_r(a_1\ge y)\le\frac{1}{y\log(1+r)},
&&y>0,\\
G_r(a_1\ge y)&\ge\frac{r}{(1+3r)\,y\log(1+r)},
&&y\ge1.
\end{aligned}
\end{equation}
\item For every integer $m\ge0$,
\begin{equation}
\label{eq:trunc-mean-exact}
\E\bigl[a_1\one_{\{a_1\le m\}}\bigr]
=\frac{1}{\log(1+r)}\left[
\log\frac{1+(m+1)r}{1+r}
-m\log\left(1+\frac{r}{1+(m+1)r}\right)\right].
\end{equation}
Consequently, for real $x\ge0$,
\begin{equation}
\label{eq:trunc-mean}
\E\bigl[a_1\one_{\{a_1\le x\}}\bigr]\le\frac{\log(1+x)}{\log(1+r)},
\end{equation}
and, as $x\to\infty$,
\begin{equation}
\label{eq:trunc-mean-asymp}
\E\bigl[a_1\one_{\{a_1\le x\}}\bigr]
=\frac{1}{\log(1+r)}\left(\log x+\log\frac{r}{1+r}-1\right)+o(1).
\end{equation}
\item For real $x\ge0$,
\[
\E\bigl[a_1^2\one_{\{a_1\le x\}}\bigr]\le\frac{x}{\log(1+r)}.
\]
\item $\E[a_1]=\infty$.
\end{enumerate}
\end{lemma}

\begin{proof}
We start with (b). The event $\{a_1\ge k\}$ is the interval
$\bigl(0,\frac{1}{1+kr}\bigr]$, so
\[
G_r(a_1\ge k)
=\frac{1}{\log(1+r)}\log\left(1+\frac{r}{1+kr}\right)
=\frac{1}{\log(1+r)}\log\frac{1+(k+1)r}{1+kr}.
\]
The asymptotic relation follows from $r/(1+kr)\sim1/k$. For the
upper bound, take $y>0$ and $k=\lceil y\rceil$. Using
$\log(1+u)\le u$ we get
\[
G_r(a_1\ge y)=G_r(a_1\ge k)
\le\frac{1}{\log(1+r)}\cdot\frac{r}{1+kr}
\le\frac{1}{k\log(1+r)}
\le\frac{1}{y\log(1+r)}.
\]
For the lower bound let $y\ge1$, so that $k\le y+1$. Since
$\log(1+u)\ge u/(1+u)$ and $1+(y+2)r\le y(1+3r)$, we obtain
\begin{align*}
G_r(a_1\ge y)
&\ge\frac{1}{\log(1+r)}\cdot\frac{r}{1+(k+1)r} \\
&\ge \frac{1}{\log(1+r)}\cdot\frac{r}{1+(y+2)r} \ge\frac{r}{(1+3r)\,y\log(1+r)}.
\end{align*}

Part (a) follows from (b), because
$(1+(i+1)r)^2-(1+ir)(1+(i+2)r)=r^2$. The inequality is again $\log(1+u)\le u$.

(c) By summation by parts,
\[
\E\bigl[a_1\one_{\{a_1\le m\}}\bigr]
=\sum_{k=1}^m\bigl(G_r(a_1\ge k)-G_r(a_1\ge m+1)\bigr).
\]
Inserting \eqref{eq:tail}, the first part of the sum is the
logarithm of a telescoping product,
\[
\prod_{k=1}^m\frac{1+(k+1)r}{1+kr}=\frac{1+(m+1)r}{1+r},
\]
and \eqref{eq:trunc-mean-exact} follows.

Now let $x\ge0$ and $m=\lfloor x\rfloor$. The term subtracted in
\eqref{eq:trunc-mean-exact} is nonnegative, and
\[
1+(m+1)r\le1+(x+1)r\le(1+x)(1+r),
\]
which proves \eqref{eq:trunc-mean}. For \eqref{eq:trunc-mean-asymp},
note that, as $x\to\infty$,
\[
m\log\left(1+\frac{r}{1+(m+1)r}\right)\longrightarrow1,
\quad
\log\frac{1+(m+1)r}{1+r}=\log x+\log\frac{r}{1+r}+o(1).
\]

(d) By (a),
\[
i^2\,G_r(a_1=i)\le\frac{1}{\log(1+r)}\cdot\frac{(ir)^2}{(1+ir)(1+(i+2)r)}
\le\frac1{\log(1+r)},
\]
and there are at most $x$ indices $i$ with $1\le i\le x$.

(e) Let $x\to\infty$ in \eqref{eq:trunc-mean-asymp} and use monotone
convergence.
\end{proof}

\begin{remark}
\label{rem:r-to-0}
Fix $y>0$. By \eqref{eq:tail},
\[
\lim_{r\to0}G_r(ra_1\ge y)=\frac{1}{1+y}.
\]
Thus, as $r\to0$, the rescaled digit $ra_1$ converges in
distribution to a Lomax (Pareto type~II) law, which is consistent
with $1/\log(1+r)\sim1/r$. As $r\to\infty$, \eqref{eq:tail} with
$k=1$ gives
\[
1-G_r(a_1=0)=G_r(a_1\ge1)=\frac{1}{\log(1+r)}\log\frac{1+2r}{1+r}
\sim\frac{\log2}{\log r}.
\]
\end{remark}

\begin{figure}[t]
\centering
\includegraphics{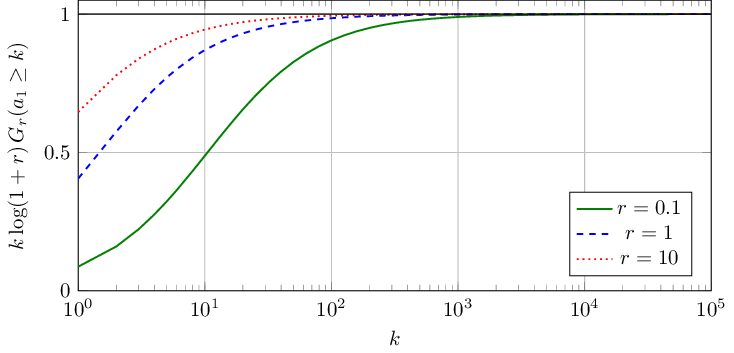}
\caption{The normalized tail $k\log(1+r)\,G_r(a_1\ge k)$ for
$r=0.1$, $1$ and $10$.}
\label{fig:tail}
\end{figure}

Figure~\ref{fig:tail} shows the normalized tail
$k\log(1+r)\,G_r(a_1\ge k)$, which tends to $1$ by
Lemma~\ref{lem:digit}(b). By \eqref{eq:tail} and $\log(1+u)\le u$,
\[
k\log(1+r)\,G_r(a_1\ge k)
=k\log\Bigl(1+\frac{r}{1+kr}\Bigr)
\le\frac{kr}{1+kr},
\]
so the convergence is from below and depends essentially on $kr$.
For small $r$ the right-hand side is close to the left-hand side,
in agreement with Remark~\ref{rem:r-to-0}.

\section{The \texorpdfstring{$\psi$}{psi}-mixing property}
\label{sec:mixing}

\subsection{A distortion bound}

For a Borel set $A\subset[0,1]$ and $k\ge1$ put
\[
f_{A,k}:=U_r^k\one_A .
\]
Taking $v=\one$ in \eqref{eq:duality} we see that
$G_r(f_{A,k})=G_r(A)$.

\begin{lemma}
\label{lem:distortion}
Let $r>0$, $k\ge1$, $(i_1,\ldots,i_k)\in\N_0^k$ and
$I=I_r(i_1,\ldots,i_k)$. Put $Q_j=q_{r,j}+rp_{r,j}$ for
$0\le j\le k$. Then
\begin{equation}
\label{eq:fI}
f_{I,k}(t)=\frac{r^k(1+rt)}{(q_{r,k}+rt\,q_{r,k-1})\,(Q_k+rt\,Q_{k-1})},
\quad t\in[0,1].
\end{equation}
The function $f_{I,k}$ belongs to $C^1([0,1])$ and satisfies
\begin{equation}
\label{eq:log-derivative}
\bigl|f_{I,k}'(t)\bigr|\le\frac{r}{1+rt}\,f_{I,k}(t),
\quad t\in[0,1],
\end{equation}
and
\begin{equation}
\label{eq:distortion}
\frac{G_r(I)}{1+r}\le f_{I,k}(t)\le(1+r)\,G_r(I),
\quad t\in[0,1].
\end{equation}
\end{lemma}

\begin{proof}
Let $\gamma_r(x)=r/\bigl((1+rx)\log(1+r)\bigr)$ be the density of $G_r$, and let
$\chi=\chi_{i_1\cdots i_k}$. The Perron--Frobenius operator of
$T_r^k$ with respect to $\lambda$ is
\[
\mathcal P_r^kf=\sum_{(j_1,\ldots,j_k)\in\N_0^k}
|\chi'_{j_1\cdots j_k}|\;f\circ\chi_{j_1\cdots j_k},
\]
and $U_r^kf=\gamma_r^{-1}\mathcal P_r^k(\gamma_rf)$
\cite[Section~4]{TomaSebe1}. 
For $f=\one_I$, the defining sum for the Perron--Frobenius
operator has only one nonzero term for Lebesgue-almost every
$t\in[0,1]$, namely the term corresponding to
$(j_1,\ldots,j_k)=(i_1,\ldots,i_k)$. Since the operator is
defined up to Lebesgue-null sets, we identify $f_{I,k}$
with the continuous representative obtained from this term.
Thus
\[
f_{I,k}(t)
=\frac{\gamma_r(\chi(t))}{\gamma_r(t)}
\,|\chi'(t)|
=\frac{1+rt}{1+r\chi(t)}\,|\chi'(t)|.
\]

From \eqref{eq:psi},
\[
1+r\chi(t)=\frac{Q_k+rt\,Q_{k-1}}{q_{r,k}+rt\,q_{r,k-1}},
\]
and \eqref{eq:fI} follows.

The numbers $Q_j$ obey the same recurrence as the $q_{r,j}$, with
$Q_0=1$ and $Q_1=1+(i_1+1)r$. By induction, $Q_j>0$ and
$Q_{j-1}\le Q_j$ for $j\ge1$. In the same way
$q_{r,j-1}\le q_{r,j}$. Put
\[
s=\frac{q_{r,k-1}}{q_{r,k}},
\qquad
\sigma=\frac{Q_{k-1}}{Q_k},
\]
both in $[0,1]$. The logarithmic derivative of \eqref{eq:fI} is
\[
\frac{f_{I,k}'(t)}{f_{I,k}(t)}
=\frac{r}{1+rt}-\frac{rs}{1+rts}-\frac{r\sigma}{1+rt\sigma}.
\]

The map $u\mapsto ru/(1+rtu)$ is increasing on $[0,1]$.
Consequently, each of the last two terms belongs to
$[0,r/(1+rt)]$, and their sum belongs to
$[0,2r/(1+rt)]$. It follows that
\[
\left|
\frac{r}{1+rt}
-\frac{rs}{1+rts}
-\frac{r\sigma}{1+rt\sigma}
\right|
\le \frac{r}{1+rt},
\]
which proves \eqref{eq:log-derivative}.

Integrating \eqref{eq:log-derivative}, for all $t,t'\in[0,1]$ we get
\[
\left|\log\frac{f_{I,k}(t)}{f_{I,k}(t')}\right|
\le\int_0^1\frac{r\,\d u}{1+ru}=\log(1+r).
\]
Because $G_r(f_{I,k})=G_r(I)$, the minimum of $f_{I,k}$ is at most
$G_r(I)$ and its maximum is at least $G_r(I)$. Together with the
previous inequality this yields \eqref{eq:distortion}.
\end{proof}

\begin{corollary}
\label{cor:fA}
Let $k\ge1$ and $A\in\sigma(a_1,\ldots,a_k)$ with $G_r(A)>0$. Then
$f_{A,k}\in C^1([0,1])$, and
\[
\frac{G_r(A)}{1+r}\le f_{A,k}\le(1+r)\,G_r(A),
\]
\[
\|f_{A,k}'\|_\infty\le r(1+r)\,G_r(A),
\qquad
\|f_{A,k}\|_L\le(1+r)^2\,G_r(A).
\]
\end{corollary}

\begin{proof}
Up to a null set, $A$ is a disjoint union of cylinders
$I$ of order $k$. Hence
\[
f_{A,k}=\sum_I f_{I,k},
\qquad
G_r(A)=\sum_I G_r(I).
\]
By Lemma~\ref{lem:distortion},
\[
\sum_I\|f_{I,k}\|_\infty
\le (1+r)\sum_I G_r(I)
=(1+r)G_r(A),
\]
and
\[
\sum_I\|f_{I,k}'\|_\infty
\le r(1+r)\sum_I G_r(I)
=r(1+r)G_r(A).
\]
Thus both series converge uniformly. In particular,
$f_{A,k}\in C^1([0,1])$, and differentiation term by term
is justified. Summing the distortion estimates gives
\[
\frac{G_r(A)}{1+r}
\le f_{A,k}(t)\le(1+r)G_r(A),
\]
while
\[
\|f_{A,k}'\|_\infty
\le r(1+r)G_r(A).
\]
Consequently,
\[
\|f_{A,k}\|_L
\le (1+r)G_r(A)+r(1+r)G_r(A)
=(1+r)^2G_r(A).
\]
\end{proof}

\subsection{Exponential \texorpdfstring{$\psi$}{psi}-mixing}

For $k,n\ge1$ let
\[
\mathcal F_1^k=\sigma(a_1,\ldots,a_k),
\qquad
\mathcal F_{k+n}^\infty=\sigma(a_{k+n},a_{k+n+1},\ldots).
\]
The $\psi$-mixing coefficients of the digit process under $G_r$
are
\[
\psi_r(n)=\sup_{k\ge1}\ \sup
\frac{|G_r(A\cap B)-G_r(A)G_r(B)|}{G_r(A)\,G_r(B)},
\]
the inner supremum being over all
$A\in\mathcal F_1^k$ and $B\in\mathcal F_{k+n}^\infty$ with
$G_r(A)G_r(B)>0$.

\begin{theorem}
\label{thm:mixing}
Let $r>0$.
\begin{enumerate}[label=\upshape(\roman*)]
\item The mixing coefficients satisfy
\begin{equation}
\label{eq:psi-general}
\psi_r(1)\le r,
\quad
\psi_r(n)\le C_r(1+r)^2\rho_r^{\,n-1}, \quad n\ge2,
\end{equation}
with $C_r$ and $\rho_r$ as in Theorem~\ref{thm:GK1}. In particular
$\psi_r(n)\le D_r\rho_r^{\,n}$ for all $n\ge1$, for some $D_r>0$.
\item If $0<r\le1$, then
\begin{equation}
\label{eq:psi-explicit}
\psi_r(n)\le r(1+r)\,\eta_r^{\,n-1},\quad n\ge1.
\end{equation}
\end{enumerate}
\end{theorem}

\begin{proof}
Let $A\in\mathcal F_1^k$ and
$B\in\mathcal F_{k+n}^\infty$. Since
\[
a_j(T_r^m x)=a_{j+m}(x),
\quad x\in\Omega_r,
\]
the definition of the digit $\sigma$-algebras gives
\[
\mathcal F_{k+n}^\infty
=
T_r^{-(k+n-1)}\mathcal F_1^\infty
\]
modulo $G_r$-null sets. Hence there exists
$B'\in\mathcal F_1^\infty$ such that
\[
B=T_r^{-(k+n-1)}B'
\quad\text{modulo }G_r.
\]
By the $T_r$-invariance of $G_r$,
$G_r(B')=G_r(B)$.

Using the duality relation \eqref{eq:duality} and the
semigroup property of $U_r$, we obtain
\begin{align*}
G_r(A\cap B)
&=\int_0^1
\one_A\cdot
(\one_{B'}\circ T_r^{k+n-1})\,\d G_r\\
&=\int_0^1
(U_r^{k+n-1}\one_A)\,\one_{B'}\,\d G_r\\
&=\int_0^1
(U_r^{n-1}f_{A,k})\,\one_{B'}\,\d G_r.
\end{align*}
Since $G_r(f_{A,k})=G_r(A)$, it follows that
\begin{align}
|G_r(A\cap B)-G_r(A)G_r(B)|
\le
\|U_r^{n-1}f_{A,k}-G_r(f_{A,k})\one\|_\infty
\,G_r(B).
\label{eq:mix-basic}
\end{align}

For $n=1$, Corollary~\ref{cor:fA} yields
\[
\frac{G_r(A)}{1+r}
\le f_{A,k}\le(1+r)G_r(A).
\]
Consequently,
\[
\|f_{A,k}-G_r(A)\|_\infty
\le rG_r(A),
\]
and \eqref{eq:mix-basic} gives
\[
\psi_r(1)\le r.
\]

For $n\ge2$, Theorem~\ref{thm:GK1} and
Corollary~\ref{cor:fA} imply
\begin{align*}
\|U_r^{n-1}f_{A,k}-G_r(A)\one\|_\infty
& \le
C_r\rho_r^{n-1}\|f_{A,k}\|_L\\
& \le
C_r(1+r)^2\rho_r^{n-1}G_r(A).
\end{align*}
Combining this estimate with \eqref{eq:mix-basic} proves
\[
\psi_r(n)\le
C_r(1+r)^2\rho_r^{n-1},
\quad n\ge2.
\]
Together with the estimate for $n=1$, this proves the
first assertion, with
\[
D_r=\frac1{\rho_r}
\max\{r,C_r(1+r)^2\}.
\]

Finally, if $0<r\le1$, we use Theorem~\ref{thm:GK2}
instead. Since $f_{A,k}\in C^1([0,1])$, we have
\begin{align*}
\|U_r^{n-1}f_{A,k}-G_r(A)\|_\infty
&\le
\eta_r^{n-1}\|f_{A,k}'\|_\infty\\
&\le
r(1+r)\eta_r^{n-1}G_r(A),
\quad n\ge1,
\end{align*}
where the last inequality follows from
Corollary~\ref{cor:fA}. Substitution into
\eqref{eq:mix-basic} proves
\[
\psi_r(n)\le
r(1+r)\eta_r^{n-1},
\quad n\ge1.
\]
This completes the proof.
\end{proof}

\begin{remark}
\label{rem:wirsing}
For $0<r\le1$, one can also use the Wirsing-type
estimate established in \cite[Section~4]{TomaSebe2}:
\[
\|U_r^mf-G_r(f)\one\|_\infty
\le
\mathcal I_r w_r^m
\left\|\frac{f'}{\varphi_r}\right\|_\infty,
\]
where $\varphi_r$ is an explicit strictly positive
continuous function on $[0,1]$,
\[
\mathcal I_r=\int_0^1\varphi_r(x)\,\d x,
\quad
w_r<\frac r2<\eta_r.
\]
Since $\varphi_r$ is strictly positive and continuous,
\[
\left\|\frac{f_{A,k}'}{\varphi_r}\right\|_\infty
\le
\frac{\|f_{A,k}'\|_\infty}
{\min_{x\in[0,1]}\varphi_r(x)}.
\]
Applying Corollary~\ref{cor:fA}, we therefore obtain
\[
\begin{aligned}
\|U_r^{n-1}f_{A,k}-G_r(A)\one\|_\infty \le
\frac{r(1+r)\mathcal I_r}
{\min_{x\in[0,1]}\varphi_r(x)}
\,w_r^{\,n-1}G_r(A).
\end{aligned}
\]
In view of \eqref{eq:mix-basic}, this yields
\[
\psi_r(n)\le
\frac{r(1+r)\mathcal I_r}
{\min_{x\in[0,1]}\varphi_r(x)}
\,w_r^{\,n-1}.
\]
Since $w_r<\eta_r$, the ratio in \eqref{eq:psi-explicit} is not
optimal. For $r=1$, much sharper information on the $\psi$-mixing
coefficients of the RCF digits is available
\cite[Chapter~2]{IosifescuKraaikamp}.
\end{remark}

In the rest of the paper, Theorem~\ref{thm:mixing} is used mostly through the following two corollaries. Their proofs are short, and
we include them for completeness.

\begin{corollary}
\label{cor:cov}
Let $k,n\ge1$. Let $X$ be $\mathcal F_1^k$-measurable and $Y$ be
$\mathcal F_{k+n}^\infty$-measurable, with $X,Y\in L^1(G_r)$. Then
$XY\in L^1(G_r)$ and
\[
\bigl|\E[XY]-\E[X]\,\E[Y]\bigr|\le\psi_r(n)\,\E|X|\,\E|Y|.
\]
If moreover $X,Y\in L^2(G_r)$, then
$|\Cov(X,Y)|\le\psi_r(n)\sqrt{\Var(X)\Var(Y)}$.
\end{corollary}

\begin{proof}
We first consider simple functions
\[
X=\sum_{i=1}^{p}x_i\one_{A_i},
\qquad
Y=\sum_{j=1}^{q}y_j\one_{B_j},
\]
where the sets $A_i\in\mathcal F_1^k$ are pairwise
disjoint and the sets $B_j\in\mathcal F_{k+n}^\infty$
are pairwise disjoint. By the definition of $\psi_r(n)$,
\[
\begin{aligned}
\bigl|\E[XY]-\E[X]\E[Y]\bigr|
&=
\left|
\sum_{i=1}^{p}\sum_{j=1}^{q}
x_i y_j
\bigl(G_r(A_i\cap B_j)-G_r(A_i)G_r(B_j)\bigr)
\right|\\
&\le
\psi_r(n)
\left(\sum_{i=1}^{p}|x_i|G_r(A_i)\right)
\left(\sum_{j=1}^{q}|y_j|G_r(B_j)\right)\\
&=
\psi_r(n)\E|X|\,\E|Y|.
\end{aligned}
\]
The same argument, applied to the nonnegative simple
functions $|X|$ and $|Y|$, gives
\[
\E|XY|
\le
(1+\psi_r(n))\,\E|X|\,\E|Y|.
\]

Now let $X\in L^1(G_r)$ and $Y\in L^1(G_r)$ be arbitrary.
Choose simple functions $X_m$ and $Y_m$, measurable with
respect to $\mathcal F_1^k$ and
$\mathcal F_{k+n}^\infty$, respectively, such that
\[
X_m\longrightarrow X,\qquad
Y_m\longrightarrow Y
\quad\text{a.e.},
\]
and
\[
|X_m|\le |X|,\qquad |Y_m|\le |Y|.
\]
By Fatou's lemma and the estimate for simple functions,
\[
\begin{aligned}
\E|XY|
&\le \liminf_{m\to\infty}\E|X_mY_m|\\
&\le (1+\psi_r(n))\,
\E|X|\,\E|Y|<\infty.
\end{aligned}
\]
Thus $XY\in L^1(G_r)$. Moreover, dominated convergence
applies to $X_mY_m$, since
$|X_mY_m|\le |XY|$, and also to the marginal
expectations. Passing to the limit in the inequality
for simple functions yields
\[
\bigl|\E[XY]-\E[X]\E[Y]\bigr|
\le
\psi_r(n)\,\E|X|\,\E|Y|.
\]
Finally, if $X,Y\in L^2(G_r)$, apply the first inequality
to $X-\E X$ and $Y-\E Y$. Since
\[
\E|Z-\E Z|
\le \sqrt{\E[(Z-\E Z)^2]}
=\sqrt{\Var(Z)},
\]
we obtain
\[
|\Cov(X,Y)|
\le
\psi_r(n)\sqrt{\Var(X)\Var(Y)}.
\]
\end{proof}

\begin{corollary}
\label{cor:ergodic}
For every $r>0$ the system $([0,1],\B,G_r,T_r)$ is mixing, and so
it is ergodic.
\end{corollary}

\begin{proof}
Let $\mathcal A$ denote the class of finite unions of
cylinders. By \eqref{eq:cyl-length}, the cylinders of order $k$
partition $\Omega_r$ into intervals of length at most
$(1+r)(r/(1+r))^k$, so every subinterval of $[0,1]$ is, up to a
null set, a countable union of cylinders. Since finite unions of
intervals are dense in $\mathcal B$ with respect to the
symmetric-difference metric
\[
d(A,B)=G_r(A\triangle B),
\]
so is $\mathcal A$.

We first prove the mixing property for sets in $\mathcal A$.
Let $A,B\in\mathcal A$. There exists $k\ge1$ such that
$A\in\mathcal F_1^k$. Moreover,
\[
T_r^{-m}B\in\mathcal F_{m+1}^\infty.
\]
Consequently, for $m\ge k$, Theorem~\ref{thm:mixing}
gives
\[
\begin{aligned}
\bigl|G_r(A\cap T_r^{-m}B)-G_r(A)G_r(B)\bigr|
\le
\psi_r(m+1-k)\,G_r(A)G_r(B)
\longrightarrow0,
\quad m\to\infty.
\end{aligned}
\]
Now let $A,B\in\mathcal B$ be arbitrary. Given
$\varepsilon>0$, choose $A_0,B_0\in\mathcal A$ such that
\[
G_r(A\triangle A_0)<\varepsilon,
\qquad
G_r(B\triangle B_0)<\varepsilon.
\]
Using the invariance of $G_r$ under $T_r$, we have
\[
G_r(T_r^{-m}B\triangle T_r^{-m}B_0)
=G_r(B\triangle B_0)<\varepsilon.
\]
It follows that, uniformly in $m$,
\[
\begin{aligned}
\bigl|G_r(A\cap T_r^{-m}B)
-G_r(A_0\cap T_r^{-m}B_0)\bigr| \le
G_r(A\triangle A_0)
+G_r(B\triangle B_0)
<2\varepsilon.
\end{aligned}
\]
Furthermore,
\[
\bigl|G_r(A)G_r(B)-G_r(A_0)G_r(B_0)\bigr|
<2\varepsilon.
\]
Since the mixing property holds for $A_0,B_0$, we conclude
that
\[
\limsup_{m\to\infty}
\bigl|G_r(A\cap T_r^{-m}B)-G_r(A)G_r(B)\bigr|
\le4\varepsilon.
\]
Letting $\varepsilon\to0$ proves the mixing property
for all Borel sets $A,B$.

Finally, mixing implies ergodicity. Indeed, if
$A\in\mathcal B$ satisfies
$T_r^{-1}A=A$ modulo a $G_r$-null set, then
$T_r^{-m}A=A$ modulo a null set for every $m\ge1$.
Hence mixing gives
\[
G_r(A)=\lim_{m\to\infty}G_r(A\cap T_r^{-m}A)
=G_r(A)^2,
\]
so $G_r(A)\in\{0,1\}$. Thus $T_r$ is ergodic.
\end{proof}

\begin{remark}
\label{rem:two-sided}
Theorem~\ref{thm:mixing} carries over to the doubly infinite
sequence $(\overline a_\ell)_{\ell\in\Z}$ of extended digits built
from the natural extension of $T_r$ in
\cite[Section~5]{TomaSebe1}. If
$A\in\sigma(\overline a_j:j\le0)$ and
$B\in\sigma(\overline a_j:j\ge n)$, then
\begin{equation}
\label{eq:two-sided}
(1-\psi_r(n))\,\overline G_r(A)\,\overline G_r(B)
\le\overline G_r(A\cap B)
\le(1+\psi_r(n))\,\overline G_r(A)\,\overline G_r(B).
\end{equation}

For events depending on finitely many coordinates, this
follows from Theorem~\ref{thm:mixing} after shifting the
indices and using the stationarity of the natural extension.
Indeed, if $A$ depends on coordinates in $[-p,0]$ and $B$
on coordinates in $[n,q]$, shifting both events by $p+1$
places them in the one-sided coordinate ranges
$[1,p+1]$ and $[p+n+1,p+q+1]$, respectively. The
separation between these ranges is $n$.

For arbitrary events in the indicated past and future
$\sigma$-algebras, choose finite-coordinate events $A_m$
and $B_m$ such that
\[
\overline G_r(A_m\triangle A)\longrightarrow0,
\qquad
\overline G_r(B_m\triangle B)\longrightarrow0.
\]
Then
\[
\overline G_r(A_m\cap B_m)
\longrightarrow\overline G_r(A\cap B),
\]
and the corresponding marginal probabilities also
converge. Passing to the limit in the two inequalities
proves \eqref{eq:two-sided}.

\end{remark}

\section{Proof of Theorem \ref{thm:intro-khinchin}}
\label{sec:khinchin}

Fix $r>0$. The idea is to cut the digits at the level
$\tau_n=n\log n$ $(n\ge3)$. Write $S_{r,n}=S_n^{(\tau)}+R_n$, where
\[
S_n^{(\tau)}=\sum_{k=1}^na_k\one_{\{a_k\le \tau_n\}},
\qquad
R_n=\sum_{k=1}^na_k\one_{\{a_k>\tau_n\}}.
\]
We show that $S_n^{(\tau)}/(n\log n)$ concentrates around $1/\log(1+r)$ and
that $R_n$ is negligible.

\medskip
\noindent\emph{The mean of the truncated sum.} By stationarity and
Lemma~\ref{lem:digit}(c),
\[
\E\bigl[S_n^{(\tau)}\bigr]=n\,\E\bigl[a_1\one_{\{a_1\le \tau_n\}}\bigr]
=\frac{n}{\log(1+r)}\bigl(\log \tau_n+O(1)\bigr).
\]
As $\log \tau_n=\log n+\log\log n$, this gives
\begin{equation}
\label{eq:Kh-mean}
\frac{\E[S_n^{(\tau)}]}{n\log n}\longrightarrow\frac{1}{\log(1+r)}.
\end{equation}

\medskip
\noindent\emph{The remainder.} If $R_n>0$, some digit $a_k$ with
$k\le n$ exceeds $\tau_n$. Stationarity and \eqref{eq:tail-bounds}
give
\[
G_r(R_n>0)\le n\,G_r(a_1>\tau_n)\le\frac{n}{n\log n\,\log(1+r)}
=\frac{1}{\log n\,\log(1+r)}\longrightarrow0 .
\]
Since $R_n\ge0$, this implies
\[
\frac{R_n}{n\log n}\longrightarrow0
\quad\text{in $G_r$-probability}.
\]

\medskip
\noindent\emph{The variance.} For fixed $n$, put
\[
X_k=a_k\one_{\{a_k\le \tau_n\}},
\quad 1\le k\le n.
\]
These variables are nonnegative and $X_k$ depends only
on $a_k$. By Corollary~\ref{cor:cov}, for $1\le j<k\le n$,
\[
|\Cov(X_j,X_k)|
\le
\psi_r(k-j)\,(\E X_1)^2,
\]
where we have used stationarity.

By Lemma~\ref{lem:digit}(c),(d),
\[
\E X_1=O(\log\tau_n),
\qquad
\E[X_1^2]=O(\tau_n).
\]
Moreover, Theorem~\ref{thm:mixing} implies
\[
\sum_{d=1}^{\infty}\psi_r(d)<\infty.
\]
Therefore,
\[
\begin{aligned}
\Var(S_n^{(\tau)})
&\le
n\,\E[X_1^2]
+2\sum_{1\le j<k\le n}
|\Cov(X_j,X_k)|\\
&\le
\frac{n\tau_n}{\log(1+r)}
+2n(\E X_1)^2
\sum_{d=1}^{\infty}\psi_r(d)\\
&=O(n\tau_n)+O(n\log^2\tau_n).
\end{aligned}
\]
Since $\tau_n=n\log n$, we conclude that
\begin{equation}
\label{eq:Kh-variance}
\Var(S_n^{(\tau)})=O(n^2\log n).
\end{equation}
By Chebyshev's inequality, for every $\varepsilon>0$,
\[
\begin{aligned}
G_r\left(
\left|
\frac{S_n^{(\tau)}-\E[S_n^{(\tau)}]}
{n\log n}
\right|>\varepsilon
\right)\le
\frac{\Var(S_n^{(\tau)})}
{\varepsilon^2n^2\log^2n}
=O\left(\frac1{\log n}\right)
\longrightarrow0.
\end{aligned}
\]
Hence,
\[
\frac{S_n^{(\tau)}-\E[S_n^{(\tau)}]}
{n\log n}
\longrightarrow0
\qquad\text{in $G_r$-probability}.
\]
Combining the preceding estimates with
\eqref{eq:Kh-mean}, we obtain
\[
\frac{S_{r,n}}{n\log n}
\longrightarrow
\frac1{\log(1+r)}
\qquad\text{in $G_r$-probability}.
\]
Finally, by \eqref{eq:dens-bounds},
\[
\lambda(E)\le
\frac{(1+r)\log(1+r)}{r}\,G_r(E)
\]
for every Borel set $E$. Thus the same convergence
holds in $\lambda$-probability.
\qed

\begin{remark}
\label{rem:no-strong-khinchin}
Theorem~\ref{thm:intro-philipp} with $a(n)=n\log(n+1)$, which is
positive, has $a(n)/n$ non-decreasing and satisfies
$\sum_n1/a(n)=\infty$, gives
\[
\limsup_{n\to\infty}
\frac{S_{r,n}}{n\log n}=\infty
\qquad\text{almost everywhere},
\]
since $\log(n+1)\sim\log n$.
Therefore, the weak law cannot be strengthened to
almost sure convergence. This is also a consequence of the theorem of
Aaronson \cite{Aaronson1977} mentioned in the Introduction, which
excludes an almost sure limit in $(0,\infty)$ for every normalizing
sequence; Theorem~\ref{thm:intro-philipp} gives, in addition, the
precise dichotomy between $\lim_n S_{r,n}/a(n)=0$ and
$\limsup_n S_{r,n}/a(n)=\infty$.

The proof also yields a quantitative estimate: for every
fixed $\varepsilon>0$,
\[
G_r\left(
\left|
\frac{S_{r,n}}{n\log n}
-\frac1{\log(1+r)}
\right|>\varepsilon
\right)
=O\left(\frac1{\log n}\right).
\]
Indeed, by \eqref{eq:Kh-mean}, the difference between
$\E[S_n^{(\tau)}]/(n\log n)$ and $1/\log(1+r)$ is
\[
O\left(\frac{\log\log n}{\log n}\right),
\]
which is smaller than $\varepsilon/3$ for all
sufficiently large $n$. The remaining probability is
then bounded by the sum of the Chebyshev estimate for
the centered truncated sum and the probability
$G_r(R_n>0)$, both of which are
$O(1/\log n)$.
\end{remark}

\section{Proof of Theorem \ref{thm:intro-DV}}
\label{sec:DV}

We follow the strategy of Diamond and Vaaler
\cite{DiamondVaaler1986}. The control of the dependence between
digits, which in the RCF case comes from the quasi-independence of
the partial quotients, is provided here by
Theorem~\ref{thm:mixing}. Lightly trimmed strong laws were studied for
general non-negative, non-integrable, mixing stationary processes by
Aaronson and Nakada \cite{AaronsonNakada2003}, and for
$\alpha$-continued fractions by Nakada and Natsui
\cite{NakadaNatsui2002}. We do not use these results; the proof below
relies only on Theorem~\ref{thm:mixing} and on the explicit tail
estimates of Lemma~\ref{lem:digit}. Fix $r>0$ and set
\[
c=\tfrac34,
\quad
n'=n(\log n)^c, \quad n\ge3.
\]
Note that $n\mapsto n'$ is increasing. The proof has four steps.

\subsection*{Step 1: at most one large digit}

\begin{lemma}
\label{lem:one-large}
For $G_r$-almost every $x$ there is $n_0(x)$ such that, for every
$n\ge n_0(x)$, at most one index $k\le n$ satisfies $a_k(x)>n'$.
\end{lemma}

\begin{proof}
Let $\psi_r^*:=\sup_{d\ge1}\psi_r(d)$, which is finite. For $y>0$
and $i<j$, Theorem~\ref{thm:mixing}, stationarity and
\eqref{eq:tail-bounds} give
\[
G_r(a_i>y,\ a_j>y)\le\bigl(1+\psi_r(j-i)\bigr)\,G_r(a_1>y)^2
\le\frac{1+\psi_r^*}{y^2\log^2(1+r)}.
\]
For $m\ge2$, let $E_m$ be the event that two indices
$i<j\le2^{m+1}$ satisfy $a_i>(2^m)'$ and $a_j>(2^m)'$. There are
fewer than $2^{2m+1}$ such pairs and $(2^m)'=2^m(m\log2)^{3/4}$, so
\[
G_r(E_m)
\le2^{2m+1}\cdot\frac{1+\psi_r^*}{4^m\log^2(1+r)\,(m\log2)^{3/2}}
=\frac{2(1+\psi_r^*)}{\log^2(1+r)\,(\log 2)^{3/2}}\;m^{-3/2}.
\]
The right-hand side is summable, so by the Borel--Cantelli lemma
only finitely many $E_m$ occur, almost surely.

Now let $2^m\le n<2^{m+1}$, and suppose two indices $i<j\le n$
satisfy $a_i,a_j>n'$. Since $n'\ge(2^m)'$, the event $E_m$ occurs.
This proves the lemma.
\end{proof}

\subsection*{Step 2: the truncated sum and its variance}

Let
\[
S_n^*=\sum_{k=1}^na_k\one_{\{a_k\le n'\}},
\qquad
J_n=\E[S_n^*],
\qquad
V_n=\Var(S_n^*).
\]
When $n$ grows, both the number of terms and the truncation level
grow. Hence $(S_n^*)_{n\ge3}$ is non-decreasing at every point, and
so is $(J_n)$. Lemma~\ref{lem:digit}(c) gives
\begin{equation}
\label{eq:Jn}
J_n=\frac{n}{\log(1+r)}\bigl(\log n'+O(1)\bigr)
=\frac{n\log n}{\log(1+r)}\bigl(1+o(1)\bigr).
\end{equation}

The variance is estimated as in Section~\ref{sec:khinchin}.
For fixed $n$, put
\[
X_k=a_k\one_{\{a_k\le n'\}},
\quad 1\le k\le n.
\]
By Lemma~\ref{lem:digit}(c),(d),
\[
\E[X_1]=O(\log n'),
\qquad
\E[X_1^2]=O(n').
\]
Moreover, Corollary~\ref{cor:cov} gives, for $1\le j<k\le n$,
\[
|\Cov(X_j,X_k)|
\le
\psi_r(k-j)\bigl(\E[X_1]\bigr)^2.
\]
Consequently,
\[
\begin{aligned}
V_n &=\Var\left(\sum_{k=1}^nX_k\right)\\
&\le n\,\E[X_1^2]
 +2\sum_{1\le j<k\le n}
 |\Cov(X_j,X_k)|\\
&\le \frac{n\,n'}{\log(1+r)}
 +2n\bigl(\E[X_1]\bigr)^2
 \sum_{d=1}^{\infty}\psi_r(d)\\
&=O(nn')+O\bigl(n(\log n')^2\bigr).
\end{aligned}
\]
Since $\displaystyle \sum_{d\ge1}\psi_r(d)<\infty$ by
Theorem~\ref{thm:mixing}, and $n'=n(\log n)^{3/4}$, we obtain
\begin{equation}
\label{eq:Vn}
V_n=O\bigl(n^2(\log n)^{3/4}\bigr).
\end{equation}

\subsection*{Step 3: almost sure behaviour of the truncated sum}

Let $\beta=5/6$ and $n_k=\lfloor\exp(k^\beta)\rfloor$, $k\ge2$. The
sequence $(n_k)$ is strictly increasing, $n_2=5$, and $n_k\to\infty$. For
$\delta>0$, Chebyshev's inequality together with \eqref{eq:Jn} and
\eqref{eq:Vn} gives
\[
G_r\bigl(|S_{n_k}^*-J_{n_k}|>\delta J_{n_k}\bigr)
\le\frac{V_{n_k}}{\delta^2J_{n_k}^2}
=O\bigl((\log n_k)^{-5/4}\bigr)=O\bigl(k^{-25/24}\bigr).
\]
This is summable in $k$. Applying the Borel--Cantelli lemma with
$\delta=1/j$, $j\ge1$, we find that $S_{n_k}^*/J_{n_k}\to1$ almost
surely.

To fill the gaps between consecutive $n_k$, observe that
$\log n_{k+1}-\log n_k\to0$. Hence $n_{k+1}/n_k\to1$ and, by
\eqref{eq:Jn}, $J_{n_{k+1}}/J_{n_k}\to1$. For
$n_k<n\le n_{k+1}$, monotonicity gives
\[
\frac{S_{n_k}^*}{J_{n_k}}\cdot\frac{J_{n_k}}{J_{n_{k+1}}}
\le\frac{S_n^*}{J_n}
\le\frac{S_{n_{k+1}}^*}{J_{n_{k+1}}}\cdot
\frac{J_{n_{k+1}}}{J_{n_k}} .
\]
Both bounds tend to $1$. Using \eqref{eq:Jn} once more,
\begin{equation}
\label{eq:Sstar}
\frac{S_n^*}{n\log n}\longrightarrow\frac{1}{\log(1+r)}
\qquad G_r\text{-a.s.}
\end{equation}

\subsection*{Step 4: conclusion}

Take $x$ in the full-measure set on which
Lemma~\ref{lem:one-large} and \eqref{eq:Sstar} hold.
For all sufficiently large $n$, at most one of the first
$n$ digits exceeds $n'$. We distinguish two cases.

If no digit among $a_1(x),\ldots,a_n(x)$ exceeds $n'$,
then
\[
S_{r,n}(x)=S_n^*(x),
\qquad
L_{r,n}(x)\le n'.
\]
Since
\[
\frac{n'}{n\log n}
=(\log n)^{-1/4}\longrightarrow0,
\]
we obtain
\[
\frac{S_{r,n}(x)-L_{r,n}(x)}{n\log n}
=
\frac{S_n^*(x)}{n\log n}+o(1).
\]

If exactly one digit among the first $n$ digits exceeds
$n'$, then, by the definition of $L_{r,n}$, this digit
is the maximum and hence equals $L_{r,n}(x)$. Therefore,
\[
S_{r,n}(x)-L_{r,n}(x)=S_n^*(x).
\]

Thus, in either case,
\[
\frac{S_{r,n}(x)-L_{r,n}(x)}{n\log n}
=
\frac{S_n^*(x)}{n\log n}+o(1).
\]
The limit in \eqref{eq:Sstar} now yields
\[
\lim_{n\to\infty}
\frac{S_{r,n}(x)-L_{r,n}(x)}{n\log n}
=
\frac{1}{\log(1+r)}.
\]
This completes the proof.
\qed

\section{Proof of Theorem \ref{thm:intro-philipp}}
\label{sec:philipp}

Fix $r>0$. Because $a(n)/n$ is non-decreasing, $a(n)\ge na(1)$.
Hence $a(n)\to\infty$, and $a(k)\le a(n)$ whenever $k\le n$.

\subsection{The case \texorpdfstring{$\sum_n1/a(n)=\infty$}{sum 1/a(n) divergent}}

Fix an integer $M\ge1$ and let $A_n=\{a_n\ge Ma(n)\}$. When $n$ is
so large that $Ma(n)\ge1$, stationarity and \eqref{eq:tail-bounds}
give
\[
G_r(A_n)\ge\frac{r}{(1+3r)\,M\,a(n)\log(1+r)} .
\]
Consequently $s_n:=\sum_{k\le n}G_r(A_k)\to\infty$.

For $j<k$, the event $A_j$ belongs to $\mathcal F_1^j$,
whereas $A_k$ belongs to $\mathcal F_k^\infty$. Hence,
Theorem~\ref{thm:mixing} yields
\[
G_r(A_j\cap A_k)
\le G_r(A_j)G_r(A_k)
   +\psi_r(k-j)G_r(A_j).
\]
Writing
\[
s_n=\sum_{k=1}^n G_r(A_k),
\]
and summing over the diagonal and the pairs $j<k$, we obtain
\[
\begin{aligned}
\sum_{j,k\le n}G_r(A_j\cap A_k)
&\le s_n+
  2\sum_{1\le j<k\le n}G_r(A_j)G_r(A_k)+
  2\sum_{1\le j<k\le n}
       \psi_r(k-j)G_r(A_j)\\
&\le s_n+s_n^2+
  2s_n\sum_{d=1}^{\infty}\psi_r(d)\\
&=s_n^2+
  \left(1+2\sum_{d=1}^{\infty}\psi_r(d)\right)s_n.
\end{aligned}
\]

The Kochen--Stone version of the Borel--Cantelli lemma
\cite{KochenStone1964} now gives
\[
G_r\Bigl(\limsup_{n\to\infty}A_n\Bigr)
\ge\limsup_{n\to\infty}
\frac{s_n^2}{\sum_{j,k\le n}G_r(A_j\cap A_k)}=1 .
\]
If $x\in\limsup A_n$, then
\[
\frac{S_{r,n}(x)}{a(n)}\ge\frac{a_n(x)}{a(n)}\ge M
\]
for infinitely many $n$. Intersecting over $M\in\N$ we get
$\limsup_nS_{r,n}/a(n)=\infty$ almost surely. Here only
$a(n)\to\infty$ was used, not the monotonicity of $a(n)/n$.

\subsection{The case \texorpdfstring{$\sum_n1/a(n)<\infty$}{sum 1/a(n) convergent}}

Let $a_n^*=a_n\one_{\{a_n\le a(n)\}}$ and $S_n^*=\sum_{k\le n}a_k^*$.
By stationarity and \eqref{eq:tail-bounds},
\[
\sum_{n\ge1}G_r\bigl(a_n>a(n)\bigr)\le\frac{1}{\log(1+r)}\sum_{n\ge1}\frac{1}{a(n)}<\infty .
\]
By the Borel--Cantelli lemma, almost surely $a_n=a_n^*$ for all but
finitely many $n$. As $a(n)\to\infty$, it is enough to show that
$S_n^*/a(n)\to0$ almost surely. We treat the mean and the
fluctuations separately.

\medskip
\noindent\emph{The mean.} By Lemma~\ref{lem:digit}(c) and
$a(k)\le a(n)$,
\[
\frac{1}{a(n)}\sum_{k=1}^n\E[a_k^*]
\le\frac{n\log(1+a(n))}{a(n)\log(1+r)}.
\]
Put $b(n)=a(n)/n$. This sequence is positive and non-decreasing, and
$\sum_n1/(nb(n))<\infty$. By Cauchy's condensation test,
$\sum_j1/b(2^j)<\infty$. Since $1/b(2^j)$ does not increase, this
forces $j/b(2^j)\to0$. For $2^j\le n<2^{j+1}$ we then have
\[
\frac{\log n}{b(n)}\le\frac{(j+1)\log2}{b(2^j)}\longrightarrow0 .
\]
In particular, $b(n)\to\infty$. Since $a(n)=nb(n)\ge1$
for all sufficiently large $n$, we have
\[
\frac{n\log(1+a(n))}{a(n)}
=\frac{\log(1+nb(n))}{b(n)}
\le
\frac{\log 2+\log n+\log b(n)}{b(n)}
\longrightarrow0.
\]
Indeed, $\log n/b(n)\to0$ by the preceding estimate,
while $\log b(n)/b(n)\to0$ and $1/b(n)\to0$.

\medskip
\noindent\emph{The fluctuations.}
By Lemma~\ref{lem:digit}(d),
\[
\begin{aligned}
\sum_{n\ge1}\frac{\Var(a_n^*)}{a(n)^2}
&\le
\sum_{n\ge1}\frac{\E[(a_n^*)^2]}{a(n)^2}\\
&\le
\frac{1}{\log(1+r)}
\sum_{n\ge1}\frac{1}{a(n)}
<\infty.
\end{aligned}
\]
Since $a_n^*$ is a measurable function of $a_n$,
the sequence $(a_n^*)_{n\ge1}$ is $\psi$-mixing, with
mixing coefficients bounded above by $\psi_r(n)$.
In particular,
\[
\sum_{n\ge1}\psi_r(n)<\infty
\]
by Theorem~\ref{thm:mixing}. Moreover, the normalizing
sequence $a(n)$ is non-decreasing and tends to infinity.
Thus all the hypotheses of
\cite[Theorem~3.3]{WangHuShenYang2010} are satisfied, and
we obtain
\[
\frac{1}{a(n)}
\sum_{k=1}^n\bigl(a_k^*-\E[a_k^*]\bigr)
\longrightarrow0
\qquad\text{almost surely.}
\]
Combining the estimates for the mean and the fluctuations,
we obtain
\[
\frac{S_n^*}{a(n)}\longrightarrow0
\qquad\text{almost surely.}
\]
On the other hand, by the Borel--Cantelli lemma,
almost surely $a_k=a_k^*$ for all but finitely many
indices $k$. Consequently,
\[
S_{r,n}-S_n^*
=\sum_{k=1}^n(a_k-a_k^*)
\]
is eventually constant, almost surely. Since
$a(n)\to\infty$, it follows that
\[
\frac{S_{r,n}-S_n^*}{a(n)}
\longrightarrow0
\qquad\text{almost surely.}
\]
Therefore,
\[
\frac{S_{r,n}}{a(n)}
\longrightarrow0
\qquad\text{almost surely,}
\]
which completes the proof of
Theorem~\ref{thm:intro-philipp}.
\qed

\section{Bounded observables of the digits}
\label{sec:bounded}

In this section $g:\N_0\to\R$ is a bounded function. We use the
notation
\[
X_k=g(a_k),
\qquad
S_n(g)=\sum_{k=1}^nX_k,
\]
\[
\mu_g=\E[g(a_1)]=\sum_{i\ge0}g(i)\,G_r(a_1=i),
\qquad
\varphi=g\circ a_1-\mu_g ,
\]
so that $S_n(g)-n\mu_g=\sum_{j=0}^{n-1}\varphi\circ T_r^j$.

\subsection{Statements}

\begin{theorem}[Central limit theorem]
\label{thm:CLT}
Let $r>0$ and let $g:\N_0\to\R$ be bounded.
\begin{enumerate}[label=\upshape(\roman*)]
\item The series
\[
\sigma_g^2=\Var(X_1)+2\sum_{k=1}^\infty\Cov(X_1,X_{k+1})
\]
converges absolutely, and $n^{-1}\Var(S_n(g))\to\sigma_g^2$.
\item $\sigma_g^2=0$ if and only if $g$ is constant on $\N_0$.
\item Suppose $g$ is not constant. Then, for every probability
measure $\nu\ll\lambda$ (in particular for $G_r$ and for $\lambda$)
and every $y\in\R$,
\[
\lim_{n\to\infty}
\nu\left(\frac{S_n(g)-n\mu_g}{\sigma_g\sqrt n}\le y\right)
=\frac{1}{\sqrt{2\pi}}\int_{-\infty}^ye^{-u^2/2}\,\d u .
\]
\end{enumerate}
\end{theorem}

\begin{theorem}[Large deviation principle]
\label{thm:LDP}
Let $r>0$ and let $g:\N_0\to\R$ be bounded. For every $t\in\R$ the
limit
\[
P(t)=\lim_{n\to\infty}\frac1n\log\E\bigl[e^{tS_n(g)}\bigr]
\]
exists. It satisfies $|P(t)|\le|t|\,\|g\|_\infty$, and $P$ is
convex. Moreover, $(S_n(g)/n)_{n\ge1}$ satisfies under $G_r$ a large
deviation principle with the good convex rate function
\[
I(\alpha)=\sup_{t\in\R}\{t\alpha-P(t)\},
\]
that is, for every closed set $F\subset\R$ and every open set
$O\subset\R$,
\begin{align*}
\limsup_{n\to\infty}\frac1n\log G_r\Bigl(\frac{S_n(g)}{n}\in F\Bigr)
&\le-\inf_FI,\\
\liminf_{n\to\infty}\frac1n\log G_r\Bigl(\frac{S_n(g)}{n}\in O\Bigr)
&\ge-\inf_OI.
\end{align*}
\end{theorem}

\begin{proposition}[The pressure near the origin]
\label{prop:pressure}
Let $r>0$ and let $g:\N_0\to\R$ be bounded. There is
$\varepsilon>0$ such that $P$ is real-analytic on
$(-\varepsilon,\varepsilon)$ and
\[
P(0)=0,\qquad P'(0)=\mu_g,\qquad P''(0)=\sigma_g^2 .
\]
If $g$ is not constant, then $P$ is strictly convex near $0$, and
$I$ is real-analytic near $\mu_g$ with
\[
I(\mu_g)=0,\qquad I''(\mu_g)=\frac{1}{\sigma_g^2},
\qquad I(\alpha)>0\ \text{ for }\alpha\ne\mu_g .
\]
\end{proposition}

\subsection{The transfer operator on Lipschitz functions}

\begin{lemma}
\label{lem:spectral}
Let $r>0$.
\begin{enumerate}[label=\upshape(\alph*)]
\item $U_r$ is a bounded operator on $L([0,1])$. On this space,
\[
U_r=\Pi_r+N_r,
\qquad
\Pi_rf=G_r(f)\,\one,
\]
where $\Pi_rN_r=N_r\Pi_r=0$ and $\|N_r^n\|_L\le C_r\rho_r^{\,n}$
for $n\ge1$. In particular, $1$ is a simple isolated eigenvalue of
$U_r$ on $L([0,1])$, and the rest of the spectrum lies in the disc
$\{|z|\le\rho_r\}$.
\item For $z\in\C$ and $f\in L([0,1])$ put
\[
U_{r,z}f(x)=U_r\bigl(e^{z\,g\circ a_1}f\bigr)(x)
=\sum_{i=0}^\infty P_{r,i}(x)\,e^{zg(i)}f\bigl(u_{r,i}(x)\bigr).
\]
The map $z\mapsto U_{r,z}$ is entire, with values in the bounded
operators on $L([0,1])$, and
\begin{equation}
\label{eq:mgf}
\E\bigl[e^{zS_n(g)}\bigr]=\int_0^1U_{r,z}^n\one\,\d G_r,
\quad n\ge1 .
\end{equation}
\end{enumerate}
\end{lemma}

\begin{proof}
(a) Write $P_{r,i}(x)=r(1+rx)/(A_iB_i)$ with $A_i=1+ir+rx$ and
$B_i=A_i+r$. Since $A_i'=B_i'=r$ and $1+rx\le A_i$,
\[
|P_{r,i}'(x)|
\le\frac{r^2}{A_iB_i}+\frac{r^2(1+rx)(A_i+B_i)}{A_i^2B_i^2}
\le\frac{3r^2}{A_iB_i}
\le\frac{3r^2}{(1+ir)(1+(i+1)r)} .
\]
The last bound telescopes, so
\[
\Upsilon_r:=\sum_{i\ge0}\|P_{r,i}'\|_\infty
\le3r\sum_{i\ge0}\left(\frac{1}{1+ir}-\frac{1}{1+(i+1)r}\right)=3r .
\]
We also have
\[
|u_{r,i}(x)-u_{r,i}(y)|\le\frac{r|x-y|}{(1+ir)^2}\le r|x-y| .
\]
Writing
\[
U_rf(x)-U_rf(y)=\sum_i\bigl(P_{r,i}(x)-P_{r,i}(y)\bigr)f(u_{r,i}(x))
+\sum_iP_{r,i}(y)\bigl(f(u_{r,i}(x))-f(u_{r,i}(y))\bigr),
\]
we get
\[
\Lip(U_rf)\le\Upsilon_r\|f\|_\infty+r\Lip(f),
\qquad
\|U_rf\|_\infty\le\|f\|_\infty,
\]
so $U_r$ is bounded on $L([0,1])$. From $U_r\one=\one$ and
$G_r(U_rf)=G_r(f)$ we get $U_r\Pi_r=\Pi_rU_r=\Pi_r$. Hence
$N_r=U_r-\Pi_r$ satisfies $N_r^n=U_r^n-\Pi_r$, and
Theorem~\ref{thm:GK1} gives $\|N_r^n\|_L\le C_r\rho_r^{\,n}$. The
spectral radius of $N_r$ is thus at most $\rho_r$.

(b) Let $U^{[k]}f=U_r\bigl((g\circ a_1)^kf\bigr)$. The argument of
(a) shows that $\|U^{[k]}\|_L\le c_r\|g\|_\infty^k$ with
$c_r=1+3r$. Therefore the series
\[
U_{r,z}=\sum_{k\ge0}\frac{z^k}{k!}\,U^{[k]}
\]
converges in operator norm, locally uniformly in $z\in\C$. For
\eqref{eq:mgf}, we show by induction on $k$ that
\[
U_r^k\bigl(e^{zS_n(g)}\bigr)=e^{zS_{n-k}(g)}\cdot U_{r,z}^k\one,
\quad 0\le k\le n,
\]
with $S_0(g)=0$. Indeed, if $k<n$, then
$e^{zS_{n-k}(g)}=e^{zg\circ a_1}\cdot\bigl(e^{zS_{n-k-1}(g)}\circ T_r\bigr)$,
and \eqref{eq:pull-out} gives
\[
U_r\bigl(e^{zS_{n-k}(g)}\,U_{r,z}^k\one\bigr)
=e^{zS_{n-k-1}(g)}\,U_{r,z}^{k+1}\one .
\]
For $k=n$ we obtain
$U_r^n\bigl(e^{zS_n(g)}\bigr)=U_{r,z}^n\one$. Integrating with
respect to $G_r$ and using \eqref{eq:duality} we obtain
\eqref{eq:mgf}.
\end{proof}

\subsection{Proof of Theorem \ref{thm:CLT}}

(i) Since $X_k$ depends only on $a_k$, Corollary~\ref{cor:cov}
gives $|\Cov(X_1,X_{k+1})|\le\psi_r(k)\Var(X_1)$, and these bounds
are summable. By stationarity,
\[
\frac1n\Var(S_n(g))=\Var(X_1)
+2\sum_{k=1}^{n-1}\Bigl(1-\frac kn\Bigr)\Cov(X_1,X_{k+1}),
\]
and dominated convergence gives the limit $\sigma_g^2$.

\medskip
(ii) The plan is to write $\varphi$ as a martingale difference plus
a coboundary with a continuous transfer function. Since
$a_1(u_{r,i}(x))=i$ for every $x\in[0,1)$, we have
\[
U_r\varphi(x)=\sum_{i=0}^\infty P_{r,i}(x)\bigl(g(i)-\mu_g\bigr),
\quad x\in[0,1).
\]
As $U_r\varphi$ is defined up to null sets, we use the right-hand
side, which is defined on the whole of $[0,1]$, as its
representative. This function is Lipschitz, with
$\Lip(U_r\varphi)\le2\|g\|_\infty\Upsilon_r$, and
$G_r(U_r\varphi)=G_r(\varphi)=0$. Hence, by
Lemma~\ref{lem:spectral}(a), the series
\[
v=\sum_{n=0}^{\infty}U_r^n(U_r\varphi)
\]
converges in the Lipschitz norm. In particular $v$ is continuous on
$[0,1]$. Let
\[
d=\varphi+v-v\circ T_r .
\]
By \eqref{eq:pull-out}, $U_r(v\circ T_r)=v$. We also have
$U_rv=v-U_r\varphi$. Hence $U_rd=0$. For $0\le j<k$,
\eqref{eq:duality} gives
\[
\int(d\circ T_r^j)(d\circ T_r^k)\,\d G_r
=\int d\,(d\circ T_r^{k-j})\,\d G_r
=\int(U_r^{k-j}d)\,d\,\d G_r=0,
\]
so the functions $d\circ T_r^j$, $j\ge0$, are pairwise orthogonal in
$L^2(G_r)$. Now
\[
S_n(g)-n\mu_g=\sum_{j=0}^{n-1}d\circ T_r^j-v+v\circ T_r^n,
\]
and $v$ is bounded. Minkowski's inequality and orthogonality yield
$n^{-1}\Var(S_n(g))\to\int d^2\,\d G_r$, that is,
\begin{equation}
\label{eq:sigma-d}
\sigma_g^2=\int_0^1d^2\,\d G_r .
\end{equation}

Assume now that $\sigma_g^2=0$. Then $d=0$ almost everywhere, which
means
\begin{equation}
\label{eq:cohom}
g\bigl(a_1(x)\bigr)-\mu_g=v\bigl(T_r(x)\bigr)-v(x)
\qquad\text{for almost every }x.
\end{equation}
Fix $i\in\N_0$ and consider the open interval
\[
\Delta_i=\left(\frac{1}{1+(i+1)r},\,\frac{1}{1+ir}\right).
\]
On $\Delta_i$ the digit $a_1$ equals $i$ and $T_r(x)=\frac{1-x}{rx}-i$ is
continuous. Since $G_r$ is equivalent to Lebesgue measure, and both
sides of \eqref{eq:cohom} are continuous on $\Delta_i$,
the identity holds at every point of $\Delta_i$. The branch $u_{r,i}$ is a continuous, strictly
decreasing map of $[0,1]$ into itself, so it has exactly one fixed
point,
\[
x_i=\frac{\sqrt{(1+ir)^2+4r}-(1+ir)}{2r}\in(0,1).
\]
As $u_{r,i}$ is strictly decreasing,
$x_i=u_{r,i}(x_i)\in\bigl(u_{r,i}(1),u_{r,i}(0)\bigr)=\Delta_i$, and
$T_r(x_i)=x_i$. Evaluating \eqref{eq:cohom} at $x_i$ gives
\[
g(i)-\mu_g=v(x_i)-v(x_i)=0 .
\]
Since $i$ was arbitrary, $g$ is constant. The converse is clear: if
$g$ is constant, $S_n(g)$ is deterministic and $\sigma_g^2=0$.

\medskip
(iii) The sequence $(X_k)$ is stationary and bounded.
Moreover, it is $\phi$-mixing, and its $\phi$-mixing coefficients
$\phi_X(n)$ satisfy
\[
\phi_X(n)\le\psi_r(n)\le D_r\rho_r^{\,n},
\]
with $D_r$ and $\rho_r$ as in Theorem~\ref{thm:mixing}. In particular,
\[
\sum_{n=1}^{\infty}\phi_X(n)^{1/2}<\infty.
\]
If $g$ is not constant, then $\sigma_g>0$ by part (ii).
The central limit theorem for $\phi$-mixing sequences
\cite[Theorem~20.1]{Billingsley1968}, applied to a
two-sided stationary extension (Remark~\ref{rem:two-sided}),
therefore gives
\[
\lim_{n\to\infty}
G_r\left(
\frac{S_n(g)-n\mu_g}{\sigma_g\sqrt n}\le y
\right)
=
\frac{1}{\sqrt{2\pi}}\int_{-\infty}^y e^{-u^2/2}\,\d u
\]
for every $y\in\R$.

To pass to other initial measures, let
$R_n=(S_n(g)-n\mu_g)/(\sigma_g\sqrt n)$. Then
\[
|R_n\circ T_r-R_n|\le\frac{2\|g\|_\infty}{\sigma_g\sqrt n}\longrightarrow0
\]
uniformly. Since $T_r$ is ergodic (Corollary~\ref{cor:ergodic}),
Zweim\"uller's theorem on strong distributional convergence
\cite[Theorem~1]{Zweimuller2007} shows that the same limit law holds
under every probability measure $\nu\ll\lambda$. \qed

\subsection{Proof of Theorem \ref{thm:LDP}}

By the natural extension described in
\cite[Section~5]{TomaSebe1}, there exists a two-sided
stationary process $(\widetilde X_k)_{k\in\mathbb Z}$
whose finite-dimensional distributions agree with those
of $(X_k)_{k\ge1}$. In particular, it takes values in
the compact interval
$[-\|g\|_\infty,\|g\|_\infty]$.

For $n\ge1$, define
\[
\psi_+(n)=
\sup\frac{\mathbb P(A\cap B)}
{\mathbb P(A)\mathbb P(B)},
\qquad
\psi_-(n)=
\inf\frac{\mathbb P(A\cap B)}
{\mathbb P(A)\mathbb P(B)},
\]
where the supremum and infimum are taken over
\[
A\in\sigma(\widetilde X_j:j\le0),
\qquad
B\in\sigma(\widetilde X_j:j\ge n),
\]
with $\mathbb P(A)\mathbb P(B)>0$.

By stationarity, Theorem~\ref{thm:mixing} applies to
finite blocks of the two-sided process. Approximation
by cylinder events then gives
\[
1-\psi_r(n)\le\psi_-(n)\le1
\le\psi_+(n)\le1+\psi_r(n).
\]
Consequently,
\[
\lim_{n\to\infty}\psi_-(n)
=
\lim_{n\to\infty}\psi_+(n)=1.
\]

Thus the two-sided stationary process
$(\widetilde X_n)_{n\in\mathbb Z}$ satisfies the uniform
strong mixing conditions required in Bryc's theorem
\cite[Theorem~2]{Bryc1992}: $\liminf_n\psi_-(n)>0$, $\psi_+(n)<\infty$
for some $n$, and the variables are bounded. Hence, with
$\widetilde S_n=\sum_{k=1}^n\widetilde X_k$, the averages
$(\widetilde S_n/n)$ satisfy the large deviation principle with a
convex rate function with compact level sets. Since
$|\widetilde S_n/n|\le\|g\|_\infty$, Varadhan's lemma
\cite[Theorem~4.3.1]{DemboZeitouni} shows that $P(t)$ exists and is
finite for every $t\in\mathbb R$, and, the rate function being convex
and lower semicontinuous, it coincides with the Legendre transform $I$
of $P$ \cite[Section~4.5]{DemboZeitouni}. Since the one-sided process and its
two-sided extension have the same finite-dimensional
distributions, the same large deviation principle holds
for $(S_n(g)/n)$ under $G_r$. The bound $|P(t)|\le|t|\,\|g\|_\infty$
is obvious. Finally, $P$ is convex because it is a pointwise limit
of the functions $t\mapsto n^{-1}\log\E[e^{tS_n(g)}]$, which are
convex by H\"older's inequality. \qed

\begin{remark}
\label{rem:LDP-lebesgue}
By \eqref{eq:dens-bounds}, a probability computed under $\lambda$
differs from the same probability under $G_r$ by a factor between
$\log(1+r)/r$ and $(1+r)\log(1+r)/r$. Such factors disappear after taking
$\frac1n\log$, so the large deviation principle also holds under
$\lambda$.
\end{remark}

\subsection{Proof of Proposition \ref{prop:pressure}}

Lemma~\ref{lem:spectral} puts us in the setting of analytic
perturbation theory for isolated eigenvalues
\cite{Kato,HennionHerve}. Since $1$ is a simple isolated
eigenvalue of $U_r$, there exist $\varepsilon>0$,
$\theta\in(\rho_r,1)$ and $C>0$ such that, for
$|z|<\varepsilon$, the operator $U_{r,z}$ has a simple
eigenvalue $\Lambda(z)$, analytic in $z$, with
\[
\Lambda(0)=1,
\qquad
|\Lambda(z)|>\frac{1+\theta}{2}.
\]
Let $\Pi_{r,z}$ denote the corresponding rank-one spectral
projection. It depends analytically on $z$, and
$\Pi_{r,0}=\Pi_r$. Define
\[
N_{r,z}=U_{r,z}-\Lambda(z)\Pi_{r,z}.
\]
After possibly shrinking $\varepsilon$, the spectral
decomposition gives
\[
U_{r,z}^n=\Lambda(z)^n\Pi_{r,z}+N_{r,z}^n,
\qquad
\|N_{r,z}^n\|_L\le C\theta^n,
\]
uniformly for $|z|<\varepsilon$ and $n\ge1$.

For real $t$, the operator $U_{r,t}$ commutes with complex
conjugation, so $\overline{\Lambda(t)}$ is also an eigenvalue of
$U_{r,t}$. For $|t|<\varepsilon$, $\Lambda(t)$ is the only eigenvalue
of $U_{r,t}$ outside the disc $\{|w|\le(1+\theta)/2\}$, hence
$\overline{\Lambda(t)}=\Lambda(t)$, that is, $\Lambda(t)$ is real.
Since $\Lambda(0)=1$ and $\Lambda$ is continuous, after shrinking
$\varepsilon$ once more, $\Lambda(t)>0$ for
$t\in(-\varepsilon,\varepsilon)$.

By \eqref{eq:mgf} and the spectral decomposition,
\[
\begin{aligned}
\E\bigl[e^{zS_n(g)}\bigr]
&=\int_0^1 U_{r,z}^n\one\,\d G_r\\
&=\Lambda(z)^n c(z)+O(\theta^n),
\end{aligned}
\]
where
\[
c(z)=\int_0^1\Pi_{r,z}\one\,\d G_r.
\]
The function $c$ is analytic and $c(0)=1$. Thus, after
possibly shrinking $\varepsilon$, $c(z)\ne0$ throughout
the disc $|z|<\varepsilon$. Since
$|\Lambda(z)|>(1+\theta)/2$, we may rewrite the preceding
asymptotic relation as
\[
\E\bigl[e^{zS_n(g)}\bigr]
=\Lambda(z)^n\bigl(c(z)+O(\theta_1^n)\bigr),
\qquad
\theta_1=\frac{2\theta}{1+\theta}<1,
\]
uniformly on a possibly smaller complex neighbourhood
of $0$.

Consequently,
\[
\frac1n\log\E\bigl[e^{zS_n(g)}\bigr]
\longrightarrow\log\Lambda(z)
\]
locally uniformly on a complex neighbourhood of $0$,
where the logarithms are chosen consistently near $z=0$.
In particular,
\[
P(t)=\log\Lambda(t)
\]
for real $t$ sufficiently close to $0$. By Cauchy's
integral formula, the derivatives of the normalized
logarithmic moment generating functions converge as
well. Hence
\[
P'(0)
=\lim_{n\to\infty}\frac1n\E[S_n(g)]
=\mu_g
\]
and
\[
P''(0)
=\lim_{n\to\infty}\frac1n\Var(S_n(g))
=\sigma_g^2,
\]
where the last equality follows from
Theorem~\ref{thm:CLT}(i).

Now suppose that $g$ is non-constant. By
Theorem~\ref{thm:CLT}(ii), $\sigma_g^2>0$. Thus $P$ is
strictly convex in a neighbourhood of $0$, and $P'$
is an analytic diffeomorphism from a neighbourhood of
$0$ onto a neighbourhood $J$ of $\mu_g$.

For $\alpha\in J$, the function
$t\mapsto t\alpha-P(t)$ attains its maximum at
\[
t_\alpha=(P')^{-1}(\alpha).
\]
Therefore,
\[
I(\alpha)=t_\alpha\alpha-P(t_\alpha),
\]
which shows that $I$ is real-analytic on $J$. Moreover,
\[
I(\mu_g)=0,\qquad
I'(\alpha)=t_\alpha,\qquad
I''(\mu_g)=\frac{1}{P''(0)}
=\frac{1}{\sigma_g^2}.
\]

Finally, let $\alpha\ne\mu_g$. Since
\[
P(t)=\mu_gt+\frac12\sigma_g^2t^2+O(t^3)
\qquad (t\to0),
\]
we have
\[
t\alpha-P(t)
=t(\alpha-\mu_g)
-\frac12\sigma_g^2t^2+O(t^3).
\]
Choosing $t$ sufficiently small with the same sign as
$\alpha-\mu_g$, the right-hand side is strictly positive.
It follows from the definition of $I$ that
\[
I(\alpha)\ge t\alpha-P(t)>0.
\]
This completes the proof.
\qed

\begin{remark}
\label{rem:zero-digit}
Take $g=\one_{\{0\}}$, so that $S_n(g)$ counts how many of the first
$n$ digits are equal to $0$. Then
\[
\mu_g=p_r:=G_r(a_1=0)=\frac{1}{\log(1+r)}\log\frac{(1+r)^2}{1+2r}.
\]
The cylinder $I_r(0,0)$ is the interval
$\bigl(\frac{1}{1+r},\frac{1+r}{1+2r}\bigr)$, which gives
\[
G_r(a_1=a_2=0)=\frac{1}{\log(1+r)}\log\frac{(1+r)(1+3r+r^2)}{(1+2r)^2}.
\]
For $r=1$ the lag-one covariance is
\[
\frac{\log(10/9)}{\log2}-\left(\frac{\log(4/3)}{\log2}\right)^2
\approx-0.0203.
\]
Thus the indicators $\one_{\{a_k=0\}}$ are not independent,
and $\sigma_g^2$ need not coincide with the Bernoulli
variance $p_r(1-p_r)$. By
Theorem~\ref{thm:CLT} and Proposition~\ref{prop:pressure},
$\sigma_g^2>0$ and
\[
I(\alpha)=\frac{(\alpha-p_r)^2}{2\sigma_g^2}+O\bigl(|\alpha-p_r|^3\bigr)
\qquad(\alpha\to p_r),
\]
while $I(\alpha)=\infty$ for $\alpha\notin[0,1]$.
\end{remark}

\section{Khinchin-type and L\'evy-type constants revisited}
\label{sec:constants}

The partial denominators of the expansion \eqref{eq:rGCF} are
\[
b_n:=1+ra_n\ge1,\quad n\ge1.
\]
We write $\Li$ for the dilogarithm, $\Li(z)=\sum_{k\ge1}z^k/k^2$ for
$|z|\le1$, continued analytically to $\C\setminus(1,\infty)$.

The almost sure behaviour of the products $b_1\cdots b_n$, of the
denominators $q_{r,n}$ and of the cylinder lengths was established
by Fern\'andez S\'anchez et al.\ \cite{Sanchez}. We recall their results in the notation of the present paper. The
series for $\log K_r$ in part~(i) is written in the equivalent form
explained in Remark~\ref{rem:khinchin-forms}.

\begin{theorem}[{\cite[Theorems~5.1, 6.1, 6.3, 6.4 and 6.5]{Sanchez}}]
\label{thm:constants}
Let $r>0$. For $G_r$-almost every (equivalently, $\lambda$-almost
every) $x\in[0,1]$:
\begin{enumerate}[label=\upshape(\roman*)]
\item \emph{(Khinchin-type constant)}
$\displaystyle\lim_{n\to\infty}\bigl(b_1(x)\cdots b_n(x)\bigr)^{1/n}=K_r$,
where
\[
\log K_r=\frac{1}{\log(1+r)}\sum_{k=1}^\infty
\log\frac{1+kr}{1+(k-1)r}\;\log\frac{1+(k+1)r}{1+kr}.
\]
\item \emph{(L\'evy-type constant)}
\[
\lim_{n\to\infty}\frac1n\log q_{r,n}(x)=\ell_r
:=-\frac{\Li(-r)}{\log(1+r)} .
\]
\item \emph{(Approximation exponent and cylinder lengths)}
\[
\lim_{n\to\infty}\frac1n\log\left|x-\frac{p_{r,n}(x)}{q_{r,n}(x)}\right|
=\lim_{n\to\infty}\frac1n\log\lambda\bigl(I_r(a_1(x),\ldots,a_n(x))\bigr)
=-h_r,
\]
where
\[
h_r:=\int_0^1\log|T_r'|\,\d G_r=2\ell_r-\log r
\]
is the metric entropy of $T_r$ with respect to $G_r$.
\end{enumerate}
\end{theorem}

\begin{remark}
\label{rem:khinchin-forms}
In \cite[Equation~(5.1)]{Sanchez} the constant is given as the
infinite product
\[
K_r=\prod_{k=1}^\infty
\left(\frac{(1+r(k+1))^2}{(1+rk)(1+r(k+2))}\right)^{\log(1+rk)/\log(1+r)},
\]
that is,
\[
\log K_r=\sum_{k\ge1}\log(1+rk)\;G_r(a_1=k),
\]
which is $\E[\log(1+ra_1)]$ written with the point probabilities of
Lemma~\ref{lem:digit}(a). Summation by parts replaces these by the
tails \eqref{eq:tail}:
\[
\E[\log(1+ra_1)]=\sum_{k\ge1}\log\frac{1+kr}{1+(k-1)r}\;G_r(a_1\ge k),
\]
and this is the series in Theorem~\ref{thm:constants}(i). The same
identity appears in the proof of \cite[Theorem~5.4]{Sanchez}. The two
series have the same sum, but they converge at different speeds:
the terms of the product form are of order $\log k/k^2$, while those
of the tail form are of order $k^{-2}$. For this reason we used the
tail form to compute Table~\ref{tab:constants}.
\end{remark}

\begin{remark}
\label{rem:levy-proof}
The L\'evy-type limit admits a direct proof based on the
invariant dynamics of $T_r$. Since $T_r'(y)=-1/(ry^2)$, the chain rule and
\eqref{eq:psi} give
\[
\prod_{j=0}^{n-1}T_r^j(x)=\frac{1}{q_{r,n}+rT_r^n(x)\,q_{r,n-1}},
\]
and the right-hand side lies between $1/((1+r)q_{r,n})$ and
$1/q_{r,n}$. Birkhoff's ergodic theorem applied to $\log x$, together
with
\[
\int_0^1\log x\,\d G_r(x)=\frac{r}{\log(1+r)}\int_0^1\frac{\log x}{1+rx}\,\d x
=\frac{\Li(-r)}{\log(1+r)},
\]
gives Theorem~\ref{thm:constants}(ii). In \cite{Sanchez} the same
limit is deduced from the asymptotics of the cylinder lengths
\cite[Theorem~6.3]{Sanchez}, which rely on the
Shannon--McMillan--Breiman theorem.
\end{remark}

\begin{remark}
\label{rem:classical}
For $r=1$ we have $b_n=a_n+1$, the usual RCF partial quotients, and
Theorem~\ref{thm:constants} gives back the classical values:
Khinchin's constant $K_1=2.68545\ldots$, L\'evy's constant
$\ell_1=\pi^2/(12\log2)$, and the entropy $h_1=\pi^2/(6\log2)$ of
the Gauss map.
\end{remark}

The preceding constants are known explicitly from
\cite{Sanchez}. We now derive their asymptotic behaviour
as the parameter $r$ approaches $0$ and $\infty$.

\begin{proposition}
\label{prop:asymptotics}
The constants of Theorem~\ref{thm:constants} behave as follows.
\begin{enumerate}[label=\upshape(\alph*)]
\item $ \displaystyle \lim_{r\to0}K_r=e$ and $\displaystyle \lim_{r\to\infty}K_r=2$.
\item As $r\to0$,
\[
\ell_r=1+\frac r4+O(r^2),
\qquad
h_r=-\log r+2+O(r).
\]
\item As $r\to\infty$,
\[
h_r=\frac{\pi^2/3+2\Li(-1/r)-\log r\,\log(1+1/r)}{\log(1+r)}
\sim\frac{\pi^2}{3\log r},
\]
\[
\ell_r=\frac{\log r}{2}+\frac{\pi^2}{6\log r}+o\Bigl(\frac1{\log r}\Bigr).
\]
\item For every $r>0$, $h_r\ge\log(1+1/r)$.
\end{enumerate}
\end{proposition}

\begin{proof}
(a) By Remark~\ref{rem:r-to-0}, as $r\to0$ the variable
$\log(1+ra_1)$ converges in distribution to $\log(1+Y)$, where
$\mathbb P(Y\ge y)=1/(1+y)$. The variable $\log(1+Y)$ is exponential with mean $1$. Moreover, the family
$\{\log(1+ra_1):0<r\le1\}$ is uniformly integrable.
Indeed, by \eqref{eq:tail-bounds} and
$r/\log(1+r)\le1+r$,
\[
G_r\bigl(\log(1+ra_1)\ge s\bigr)
\le G_r\Bigl(a_1\ge\frac{e^s-1}{r}\Bigr)
\le\frac{1+r}{e^s-1}.
\]
Hence $\log K_r\to1$.

As $r\to\infty$, the term $k=1$ of the series in
Theorem~\ref{thm:constants}(i) equals
$\log\frac{1+2r}{1+r}\to\log2$. For $k\ge2$ we have
\[
\frac{1+kr}{1+(k-1)r}\le\frac{k}{k-1},
\qquad
\frac{1+(k+1)r}{1+kr}\le\frac{k+1}{k},
\]
so the remaining terms add up to at most
$\frac{1}{\log(1+r)}\sum_{k\ge2}\log\frac{k}{k-1}\log\frac{k+1}{k}$, which
tends to $0$. Hence $\log K_r\to\log2$.

(b) Use $\Li(-r)=-r+r^2/4+O(r^3)$ and $\log(1+r)=r-r^2/2+O(r^3)$.

(c) Use the inversion formula
\[
\Li(-r)+\Li(-1/r)=-\frac{\pi^2}{6}-\frac12\log^2r,
\quad r>0.
\]
Inserting $-\Li(-r)=\frac{\pi^2}{6}+\frac12\log^2r+\Li(-1/r)$ into
$\ell_r$ and into $h_r=2\ell_r-\log r$ gives the formula for $h_r$,
because $\log^2r-\log r\,\log(1+r)=-\log r\,\log(1+1/r)$. Both
asymptotic relations follow, since $\Li(-1/r)=O(1/r)$ and
$\log(1+1/r)=O(1/r)$.

(d) By \eqref{eq:cyl-length}, every cylinder of order $n$ has
length at most $(1+r)\bigl(r/(1+r)\bigr)^n$. Taking logarithms,
dividing by $n$ and using Theorem~\ref{thm:constants}(iii), we get
$-h_r\le\log\bigl(r/(1+r)\bigr)$.
\end{proof}

\begin{figure}[H]
\centering
\includegraphics{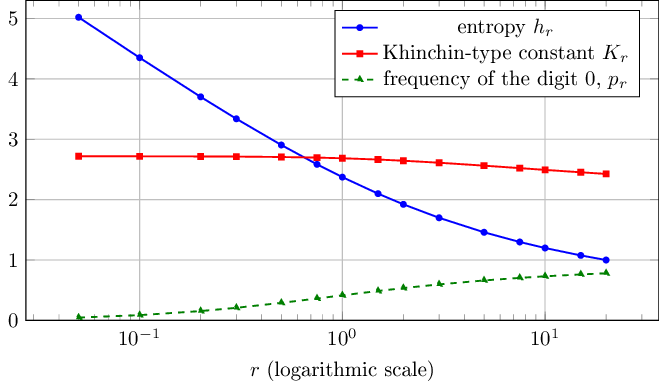}
\caption{The entropy $h_r$, the Khinchin-type constant $K_r$ and the
frequency $p_r$ of the digit $0$, as functions of $r$.}
\label{fig:constants}
\end{figure}

Table~\ref{tab:constants} collects numerical values of the
principal constants associated with the $r$-GCF system and
the limit theorems established above. They were computed from the
tail series in Theorem~\ref{thm:constants}(i)
(see Remark~\ref{rem:khinchin-forms}), the
closed forms in parts (ii) and (iii), and the formula for $\eta_r$ in Theorem~\ref{thm:GK2},
which is available here only for $0<r\le1$. The computations were carried
out with a working precision of $25$ significant digits, and the values
are rounded to four decimal places.
Figure~\ref{fig:constants} shows $h_r$, $K_r$ and $p_r$ as
functions of $r$. Their behaviour at the ends of the range agrees
with Proposition~\ref{prop:asymptotics} and
Remark~\ref{rem:r-to-0}.

\begin{table}[H]
\centering
\caption{Numerical values of $1/\log(1+r)$ (the constant in
Theorems~\ref{thm:intro-khinchin} and~\ref{thm:intro-DV}), of the
frequency $p_r=G_r(a_1=0)$ of the digit $0$, of the Khinchin-type
constant $K_r$, the L\'evy-type constant $\ell_r$, the entropy
$h_r$, and of the Sz\"usz ratio $\eta_r$ from
\eqref{eq:psi-explicit}.}
\label{tab:constants}
\begin{tabular}{ccccccc}
\toprule
$r$ & $1/\log(1+r)$ & $p_r$ & $K_r$ & $\ell_r$ & $h_r$ & $\eta_r$\\
\midrule
$0.1$  & $10.4921$ & $0.0871$ & $2.7176$ & $1.0241$ & $4.3507$ & $0.0533$\\
$0.25$ & $4.4814$  & $0.1829$ & $2.7146$ & $1.0572$ & $3.5006$ & $0.1453$\\
$0.5$  & $2.4663$  & $0.2905$ & $2.7063$ & $1.1059$ & $2.9050$ & $0.3266$\\
$1$    & $1.4427$  & $0.4150$ & $2.6855$ & $1.1866$ & $2.3731$ & $0.7592$\\
$2$    & $0.9102$  & $0.5350$ & $2.6448$ & $1.3078$ & $1.9224$ & --\\
$5$    & $0.5581$  & $0.6617$ & $2.5631$ & $1.5344$ & $1.4594$ & --\\
$10$   & $0.4170$  & $0.7303$ & $2.4928$ & $1.7508$ & $1.1991$ & --\\
\bottomrule
\end{tabular}
\end{table}

\section{Concluding remarks and open problems}
\label{sec:conclusion}

We have established several limit theorems for the digit
process of the $r$-GCF expansion, valid for every $r>0$.
The digit sum satisfies a weak law with normalization
$n\log n$ and limit $1/\log(1+r)$. Almost surely, the
same limit holds after the largest digit is removed.
Moreover, Philipp's dichotomy shows that, for every
positive sequence $a(n)$ such that $a(n)/n$ is
non-decreasing, the normalized sums either converge to
zero or have infinite limsup, according as
$\sum_n 1/a(n)$ converges or diverges.

These results rely on the exponential $\psi$-mixing
property established in Theorem~\ref{thm:mixing}. 
The proof of this property combines the Lipschitz-norm
Gauss--Kuzmin estimate established in this paper for all
$r>0$, the explicit Sz\"usz estimate of \cite{TomaSebe2}
for $0<r\le1$, and the distortion estimate of
Lemma~\ref{lem:distortion}.
In the proofs of the digit-sum limit theorems, this
lemma is the only place where the convergents
$p_{r,n}/q_{r,n}$ enter. Its distortion constant
$1+r$ is valid for all $r>0$. The normalization
constant $1/\log(1+r)$ is determined by the tail
asymptotics
\[
G_r(a_1\ge k)\sim\frac{1}{k\log(1+r)}.
\]

For bounded observables of the digits, we have also
proved a central limit theorem and a large deviation
principle. The asymptotic variance in the central limit
theorem vanishes if and only if the observable is
constant. In addition, the associated pressure function
is analytic in a neighbourhood of the origin, and its
first two derivatives determine the mean and the
asymptotic variance, respectively.

Several questions remain open.

\smallskip
\noindent\textbf{Explicit mixing rates for $r>1$.}
For $0<r\le1$, Theorem~\ref{thm:mixing} provides an
explicit exponential rate through the Sz\"usz estimate.
For $r>1$, the rate $\rho_r$ is obtained from the
quasi-compactness argument in the proof of
Theorem~\ref{thm:GK1}. The argument does not provide
an explicit value of this rate. It would be useful to
obtain explicit Sz\"usz-type or Wirsing-type estimates in
this range, and hence explicit bounds for the
corresponding $\psi$-mixing coefficients.

\smallskip
\noindent\textbf{Unbounded observables.}
Theorem~\ref{thm:LDP} concerns bounded functions
of the digits. It remains to investigate large deviations
for unbounded observables, in particular
$\log(1+ra_n)$. Other questions include the global
analyticity of the associated pressure function and
the multifractal spectrum of digit frequencies, such
as the frequency of the digit $0$.

\smallskip
\noindent\textbf{Exceptional sets.}
The Hausdorff dimensions of sets defined by bounded
digits, digits tending to infinity, and prescribed
relative growth of $L_{r,n}$ with respect to
$S_{r,n}-L_{r,n}$ have been investigated for
$\theta$-expansions and $N$-expansions
\cite{ChituSebeLascu2026,SebeLascuSelmi2025,SebeLascuSelmiPM}.
The corresponding problems for the $r$-GCF expansion
remain open. The admissibility of the digit $0$
introduces a feature absent from the classical
continued fraction setting. In particular, the set
of points whose digits all belong to $\{0,1\}$
plays the role of the set of points whose classical
partial quotients belong to $\{1,2\}$.
For $r=1$, these two sets coincide, since the
classical partial quotients are $a_n+1$.
Determining the Hausdorff dimensions and finer
geometric properties of these exceptional sets for
general $r>0$ is a natural direction for further
research.

\section*{Statements and Declarations}

\noindent\textbf{Funding.} No funding was received for conducting
this study.

\smallskip
\noindent\textbf{Competing Interests.} The authors have no competing
interests to declare that are relevant to the content of this
article.

\smallskip
\noindent\textbf{Data Availability.} No external datasets were used.
The numerical values in Table~\ref{tab:constants} and
Figure~\ref{fig:constants} are computed from the formulas given in
the paper.

\section*{Declaration of generative AI and AI-assisted
technologies in the manuscript preparation process}

The authors declare that no generative AI or AI-assisted
technologies were used in the preparation of this manuscript.

\end{document}